\documentclass[12pt,a4paper,reqno]{amsart}
\usepackage{graphicx} % Required for inserting images
\usepackage{xcolor}
\usepackage{amssymb,amsmath,amsthm,mathtools,xspace,comment}
\usepackage[bbgreekl]{mathbbol}
  \DeclareSymbolFontAlphabet{\mathbb}{AMSb}
  \DeclareSymbolFontAlphabet{\mathbbl}{bbold}

\makeindex
\usepackage{enumitem}
\usepackage{mathrsfs,calligra}
\usepackage{here,float}
\usepackage[all]{xy}
\usepackage{geometry}
\usepackage{hyperref}

\usepackage[backend=biber, 
style=alphabetic,
  maxbibnames=99,
  maxcitenames=5,
sorting=nyt, 
url=false, 
isbn=false,
eprint=true,
doi=false,
]{biblatex}
\AtEveryBibitem{%
  \clearlist{language}%
  \clearfield{edition}%
  \clearname{translator}%
  \clearfield{number}%
}
\renewbibmacro{in:}{}
\DeclareFieldFormat
  [article,incollection,inproceedings]
  {title}{#1}

\makeatletter
\def\input@path{{./}{../}}
\graphicspath{{./figures/}}
\makeatother

\newcommand{\caseR}{\ensuremath{\mathrm{(R)}}}
\newcommand{\caseC}{\ensuremath{\mathrm{(C)}}}
\newcommand{\caseH}{\ensuremath{\mathrm{(H)}}}

\newcommand{\HB}{\widetilde{H}}

\newcommand{\tildebeta}{\widetilde{\beta}}
\newcommand{\tildegamma}{\widetilde{\gamma}}
\newcommand{\tensor}{\otimes}
\newcommand{\calA}{\mathcal{A}}
\newcommand{\calE}{\mathcal{E}}

\newcommand{\calO}{\mathcal{O}}

\newcommand{\calU}{\mathcal{U}}

\newcommand{\calW}{\mathcal{W}}

\newcommand{\conjugate}[1]{\overline{#1}}

\numberwithin{equation}{section}

\newtheorem{theorem}{Theorem}[section]
\newtheorem{lemma}[theorem]{Lemma}

\newtheorem{corollary}[theorem]{Corollary}

\theoremstyle{definition}

\newtheorem{definition}[theorem]{Definition}
\newtheorem{remark}[theorem]{Remark}

\newtheorem{convention}[theorem]{Convention}

\newcounter{penum}

\newcommand{\skipover}[1]{}

\newcommand{\smallvstrut}{\vphantom{\Bigm|}}

\newcommand{\Z}{\mathbb{Z}}

\newcommand{\R}{\mathbb{R}}
\newcommand{\C}{\mathbb{C}}
\newcommand{\F}{\mathbb{F}}

\newcommand{\bbH}{\mathbb{H}}

\newcommand{\bbF}{\mathbb{F}}

\newcommand{\Xfv}{\mathfrak{X}}

\newcommand{\Lie}{\qopname\relax o{Lie}}

\newcommand{\GL}{\mathrm{GL}}
\newcommand{\U}{\mathrm{U}}

\newcommand{\Sp}{\mathrm{Sp}}

\newcommand{\SO}{\mathrm{SO}}

\newcommand{\Mat}{\mathrm{M}}

\newcommand{\diag}{\qopname\relax o{diag}}

\newcommand{\charfun}{\mathbf{1}}

\newcommand{\End}{\qopname\relax o{End}}

\newcommand{\Stab}{\qopname\relax o{Stab}}

\newcommand{\sgn}{\qopname\relax o{sgn}}
\newcommand{\vol}{\qopname\relax o{vol}}
\newcommand{\unitmatrix}{\mathbbl{1}}

\newcommand{\leftaction}{\mathrel{\raisebox{.4em}[0pt][0pt]{$\curvearrowright$}}}

\renewcommand{\Im}{\qopname\relax o{Im}}
\renewcommand{\Re}{\qopname\relax o{Re}}

\newcommand{\pf}{\qopname\relax o{pf}}
\newcommand{\Mdet}{\qopname\relax o{Mdet}}
\newcommand{\Ddet}{\qopname\relax o{Ddet}}

\newcommand{\dblFV}{\Xfv}

\newcommand{\FlagVar}{\mathscr{F}\!\ell}

\newcommand{\lie}[1]{\mathfrak{#1}}

\newcommand{\bborbit}{\mathbb{O}}
\newcommand{\calorbit}{\mathcal{O}}

\newcommand{\transpose}[1]{\,{}^t{#1}}
\newcommand{\wfrac}[2]{\dfrac{\,{#1}\,}{\,{#2}\,}}

\newcommand{\norm}[1]{\|{#1}\|}

\newcommand{\eb}{\boldsymbol{e}}

\newcommand{\nopicture}[1]{}

\newcommand{\fk}{\mathfrak{k}}

\newcommand{\fu}{\mathfrak{u}}

\newcommand{\gl}{\mathfrak{gl}}

\newcommand{\vspan}{\qopname\relax o{span}}
\newcommand{\cspan}[1]{\vspan_{\C}\{ {#1} \}}

\newcommand{\LL}{\langle}
\newcommand{\RR}{\rangle}

\newcommand{\ee}{\varepsilon}

\newcommand{\LGr}{\qopname\relax o{LGr}}

\newcommand{\Sym}{\qopname\relax o{Sym}}
\newcommand{\Alt}{\qopname\relax o{Alt}}
\newcommand{\Her}{\qopname\relax o{Her}}

\newcommand{\sign}{\operatorname{sgn}}

\newcommand{\IHilbert}{L^2\mathchar`-\mathrm{Ind}}

\newcommand{\IContG}{C_{G/P}^{0}}
\newcommand{\IContH}{C_{H/B_{H}}^{0}}
\newcommand{\Iinfty}{C^{\infty}\mathchar`-\mathrm{Ind}}

\newcommand{\betam}{m}

\title[Integral Intertwiners]
{Integral intertwining operators for degenerate principal series representations 
\\
--- Hermitian tube domain cases
}

\author[K.\,Nishiyama and T.\,Tauchi]{Kyo Nishiyama$^{1}$ and Taito Tauchi$^{2}$}

\address{$^{1,2}$\; Department of Mathematics, Aoyama Gakuin University, Sagamihara, Japan}

\email{kyo.nishiyama@gmail.com$^1$,
tauchi@math.aoyama.ac.jp$^2$}

\date{2026/12/16}

\begin{document}
\begin{abstract}
Let $(G,H)$ be a real reductive symmetric pair,
$P$ and $Q$ parabolic subgroups of $G$ and $H$, respectively,
and consider $H$-intertwining operators between the (degenerate) principal series representations on the flag varieties $ G/P $ and $ H/Q $.
In this article, 
we construct integral intertwining operators for the noncompact symmetric pairs
$(\Sp_{2n}(\R),\GL_n(\R))$, $(\U(n,n),\GL_n(\C))$, and
$(\SO^*(4n),\GL_n(\bbH))$ in a unified framework based on the theory of prehomogeneous vector spaces in the case
where $P$ is the Siegel parabolic subgroup of $G$, 
and $Q$ is a minimal parabolic subgroup of $H$.

We determine the basic relative invariants on some prehomogeneous vector spaces associated to the open Bruhat cell of the flag variety,
and use such relative invariants as a kernel of the integral intertwining operators.
Moreover, we determine the finite-dimensional image of the intertwining operator when the parameters are in the weight lattice with certain compatibility conditions.

This extends the result by Nishiyama and {\O}rsted, which studies the case where $(G,H) = (\Sp_{2n}(\R),\GL_n(\R))$ and $Q$ is a maximal parabolic subgroup of $H = \GL_n(\R) $.
\end{abstract}

\maketitle

\section{Introduction}

Let $ G $ be a connected real reductive algebraic group and 
consider an involutive automorphism $ \sigma $ of $ G $.  
A subgroup $ H $ of $ G $ is called a symmetric subgroup if it satisfies 
$ G_0^{\sigma} \subset H \subset G^{\sigma} $, 
where $ G^{\sigma} = \{ g \in G \mid \sigma(g) = g \} $ is the subgroup of fixed points of $ \sigma $ and 
$ G_0^{\sigma} $ denotes the connected component of $ G^{\sigma} $.
We call $ (G, H) $ a \emph{real reductive symmetric pair} (see Table \eqref{eq:intro-settings} below for examples).  
Take a parabolic subgroup $ P $ of $ G $ and a parabolic subgroup $ Q $ of $ H $ ($ Q $ is the normalizer of a parabolic subalgebra of the Lie algebra $ \lie{h} $ of $ H $).

The geometry of $H$-orbits on the products of the flag varieties $ \dblFV = G/P \times H/Q $ is a natural source of integral intertwining operators between the (degenerate) principal series representations on $ G/P $ and $ H/Q $.  
More precisely, one can construct such integral intertwining operators by using relative invariants on an extended open Bruhat cell of $G/P$ as an integral kernel if $H$ is contained in the Levi subgroup of $P$.  
The extended open Bruhat cell naturally contains open orbits of the double flag variety $ \dblFV $.  
From this viewpoint, we can use the geometry of the real double flag variety $\dblFV = G/P \times H/Q $
(\cite{NT.2026}, also see \cite{Fresse.Nishiyama.Overview}) 
to study the analysis of so-called symmetry breaking operators (\cite{Kobayashi.Speh.2015}).

The construction of integral intertwining operators described above was used by \cite{Nishiyama.Orsted.2018} for the pair $G=\Sp_{2 n}(\R)$ and $H = \GL_{n}(\R)$, where
$P$ is the Siegel parabolic subgroup of $G$, and $Q$ is a maximal parabolic subgroup of $H$.
In this setting, $G$ is the isometry group of a skew-symmetric bilinear form (or equivalently skew-Hermitian bilinear form over $\F = \R$),
and $H \subset G$ is the subgroup that stabilizes a polar decomposition by opposite Lagrangian (i.e., maximal isotropic) subspaces of $\R^{2n}$.

The aim of this article is to extend the construction of \cite{Nishiyama.Orsted.2018} for the case $\F = \R$ to the case $\F = \R, \C$ and $\bbH$ (the skew field of quaternionic numbers) in a uniform way, and at the same time, to replace the maximal parabolic subgroup $Q \subset H$ by a minimal parabolic subgroup.
In order to state the main results, we introduce some notation.

\subsection{Main results}

In each of three cases $\F=\R,\C$ and $\bbH$, 
we use the following notations throughout in this paper.  
\begin{equation}\label{eq:intro-settings}
\begin{array}{c|c|c|c|c|c|c}
 &\F&G&H&B_H&\lie{u} \simeq \Her_{n}(\F)& \kappa \\\hline
\caseR&\R&\Sp_{2n}(\R)&\GL_n(\R)&B_n(\R)&\Sym_n(\R)&(n+1)/2\\
\caseC&\C&\U(n,n)&\GL_n(\C)&B_n(\C)&\Her_n(\C)& n \\
\caseH&\bbH&\SO^*(4n)&\GL_n(\bbH)&B_n(\bbH)&\Her_n(\bbH)& 2n-1.
\end{array}
\end{equation}
Namely, $G$ is the isometry group of a skew-Hermitian form on $\F^{2n}$,
$H \subset G$ is the stabilizer of a polar decomposition by two opposite Lagrangian (i.e., maximal isotropic) subspaces $W^{+},W^{-}$ in $ \F^{2n} $,
and $B_{H}$ a minimal parabolic subgroup of $H$
(see Section \ref{Section-Preliminary} for details).  
Note that $ \kappa = \frac{1}{2}(n - 1) \dim_{\R}\F + 1 $ and $ \dim_{\R} \Her_{n}(\F) = n \kappa $.  

We also write $P$ for the Siegel parabolic subgroup of $G$, which is the stabilizer subgroup of $W^{+}$. Then $ G/P $ is identified with the space of all Lagrangian subspaces in $ \F^{2n} $, and called the \emph{Lagrangian Grassmannian variety} over $ \F $, which is denoted as $ \LGr_n(\F^{2n}) $. 
Moreover, $P$ has the Levi decomposition $P = H \ltimes U$, where $U$ is the abelian unipotent radical of $P$ isomorphic to $ \Her_{n}(\bbF)$.  
Then, we consider the \emph{double flag variety}
\begin{equation*}%\label{eq:intro-double-flag}
 \dblFV=H/B_H\times G/P \simeq \FlagVar(\F^n) \times \LGr_n(\F^{2n})
\end{equation*}
with diagonal $H$-action, where $\FlagVar(\F^n) \simeq H/B_{H}$ is the complete flag variety.
In the three cases listed in \eqref{eq:intro-settings}, the double flag variety $ \dblFV $ is \emph{of finite type}, namely,
there are only finitely many $ H $-orbits in $ \dblFV  $,
and thus, there exists an open $H$-orbit.
For these facts about the double flag varieties, we refer the readers to \cite{NT.2026} and \cite{Fresse.Nishiyama.Overview}.

As mentioned before, we construct $H$-intertwining operators between (degenerate) principal series representations on $G/P$ and $H/B_{H}$ by using relative invariants on a real prehomogeneous space associated to the double flag variety $\dblFV=H/B_H\times G/P$.
For such purpose, 
we define a real representation of $H \times B_{H}$ by
\begin{equation}\label{eq:PreHomIntro}
\begin{aligned}
\HB \coloneqq H \times B_{H}
= \GL_n(\F) \times B_n(\F) 
&\leftaction V = \Her_n(\F) \times \Mat_n(\F) 
\\
(a,b) \cdot (z, y) & = ((a^*)^{-1} z a^{-1}, a y b^{-1}),
\end{aligned}
\end{equation}
which is in fact prehomogeneous, namely, there exists an open $\HB$-orbit on $V$ (see Lemma \ref{Lem:HBV-prehom}).
Note that the motivation of the definition of the representation \eqref{eq:PreHomIntro} is in the following diagram:
\begin{equation*}
	V = \Her_{n}(\F) \times \Mat_{n}(\F) \supset \Her_{n}(\F) \times H  \hookrightarrow G/P \times H  \twoheadrightarrow G/P \times H/B_{H} = \dblFV,
\end{equation*}
where the space of Hermitian matrices is embedded as the open Bruhat cell: $\Her_{n}(\F) \hookrightarrow G/P$.

In Section~\ref{Sec:BasicRelInv}, we determine the basic relative invariants of a complexification $V_{\C}$ of $V$ by applying the highest weight theory (Corollaries \ref{Cor:BasicR}, \ref{Cor:BasicC}, and \ref{Cor:BasicH}).
By using these relative invariants, 
we define the integral kernel function by \eqref{eq:IntroKernelSign} given below. 
(See Convention \ref{Conv:H.det} and \S \ref{subsec:pfaffians.quaternionic.determinant} for the precise definition in the case $\F=\bbH$.)

\begin{definition}[Definition \ref{Def:KernelK-signature}]
For $ \varepsilon =(\varepsilon_{1},\dots,\varepsilon_{n}) \in \{-1,1\}^{n} $, we define 
\begin{equation}\label{eq:OSignIntro}
 \calO_\varepsilon =
 \left\{(z,y)\in V \Bigm| 
 \varepsilon_k  \sgn(\Delta_{k-1}(y^* z y)) 
 =\sgn(\Delta_k(y^* z y))\neq 0 \:\: \text{ for }1\leq k\leq n\right\} , 
\end{equation}
where 
$\Delta_{k} \colon \Her_{n}(\F) \to \R$ is the principal $k$-minor with the convention $\Delta_{0}(z) = 1$,
and $\sgn \colon \mathbb{R} \to \{-1,0,1\}$ is the sign function.
Let us denote by $\charfun_{\calorbit_{\varepsilon}}$ the characteristic function of $ \calorbit_{\ee} $.  

For $ \alpha \in \C , \beta \in \C^n $ and $\varepsilon \in \{-1,1\}^{n}$,
we define a function $K_{\varepsilon}^{\alpha,\beta}$ on $ V = \Her_{n}(\bbF) \times \Mat_{n}(\bbF)$ by
\begin{equation}\label{eq:IntroKernelSign}
 K_{\varepsilon}^{\alpha,\beta}(z,y) 
 =\charfun_{\calorbit_{\varepsilon}}(z,y) \, |\det z|^{\frac{\alpha}{2}} \, \prod_{k=1}^n |\Delta_k(y^{*} z y)|^{\frac{\beta_k}{2}} .
\end{equation}
\end{definition}

\begin{remark}
$\{\calorbit_{\varepsilon}\mid \varepsilon \in \{-1,1\}^{n}\}$ is the set of all open $ \HB $-orbits of the prehomogeneous space $ V $ in \eqref{eq:PreHomIntro} (see Lemma \ref{eq:real-open-orbit-epsilon}).  They are bijectively corresponding to the set of open orbits in the double flag variety $ \dblFV $.
\end{remark}

The first main result of this article is that 
the integral operator with the kernel function $K_{\varepsilon}^{\alpha,\beta}$ defines the desired intertwining operator between 
the spherical (degenerate) principal representations
under some condition of the parameters, which guarantees the convergence of the integral. 
For the precise statement, we define
\begin{align*}
	\chi_{\alpha}(a) &= |\det a|^{\alpha}\quad ( a \in \GL_{n}(\bbF)), \qquad \\
	\eta_{\beta}(b) &= |\Delta(b)|^{\beta} \coloneqq |\Delta_{1}(b)|^{\beta_{1}} \cdots |\Delta_{n}(b)|^{\beta_{n}}\quad ( b \in B_{n}(\F) = B_{H}),
\end{align*}
where $\alpha \in \C$ and $\beta =(\beta_{1},\dots,\beta_{n}) \in \C^{n} $.
We also write
\begin{equation}\label{eq:IntroInduction}
\begin{split}
 \Iinfty^{G}_{P}(\chi_{\alpha})
&= \{ f \in C^{\infty}(G) \mid f(g p)=|\det p |^{-\alpha}f(g)\quad \textrm{for } g \in G \textrm{ and } p \in P \} ,
 \\
 \Iinfty^{H}_{B_{H}}(\eta_{\beta})
&= \{ f \in C^{\infty}(H) \mid f(h b)=|\Delta(b)|^{-\beta}f(h) \quad \textrm{for } h \in H \textrm{ and } b \in B_{H} \} 
\end{split}
\end{equation}
for the unnormalized smooth parabolic inductions, where we extend the character $\chi_{\alpha}$ of $\GL_{n}(\F)$ to $P=H \ltimes U$ by the composition of the projection $P \twoheadrightarrow H$ followed with the isomorphism $ H \xrightarrow{h^{-1}} \GL_{n}(\F)$ given in \eqref{eq:common-levi-embedding}.
Note that we have the open embedding 
\begin{equation*}
	n^{-} \colon \Her_{n}(\F) \simeq U^{-} \simeq U^{-}P/ P \hookrightarrow G/P
\end{equation*}
by which we abbreviate $f(z) \coloneqq f(n^{-}(z))$ for $f \in \Iinfty^{G}_{P}(\chi_{\alpha})$.

\begin{theorem}[Theorem \ref{thm:continuity.of.intertwinerSmooth}]\label{Thm:IntroIntertwinerSmooth}
Assume that
$\alpha \in \C$ and $\beta \in \C^{n}$ satisfy
\begin{equation}\label{eq:Introrevised-convergence-region}
%\Re \alpha \geq 2\kappa, \qquad 
\Re \beta_k \geq 0 \: (1\leq k\leq n), \qquad
\Re \alpha - \sum_{k=1}^{n} \Re \beta_k  > 2 \kappa - 1,
\end{equation}
where $\kappa$ is given in \eqref{eq:intro-settings}.
Then, for any $\varepsilon \in \{-1,1\}^{n}$, the integral operator 
\begin{equation}\label{eq:TSignIntro}
	T_{\varepsilon}^{\alpha,\beta}f(y) \coloneqq \int_{\Her_{n}(\F)} f(z) K_{\varepsilon}^{\alpha, \beta}(z,y) |\det z|^{-\kappa} dz,
	\qquad (y \in \GL_{n}(\F) = H)  
\end{equation}
with the kernel $K_{\varepsilon}^{\alpha,\beta}$ defined in \eqref{eq:IntroKernelSign}
gives a continuous $H$-intertwining operator between the unnormalized smooth parabolic inductions defined in \eqref{eq:IntroInduction}:
\begin{equation*}
	T_{\varepsilon}^{\alpha,\beta} \colon \Iinfty^{G}_{P}(\chi_{\alpha}) \to \Iinfty^{H}_{B_{H}}(\eta_{-\beta}).
\end{equation*} 
\end{theorem}

\begin{remark}
Note the minus sign for the character $ \eta_{-\beta} $.  
There is an analogue of Theorem \ref{Thm:IntroIntertwinerSmooth} for $L^{2}$-inductions.  See Theorem \ref{thm:continuity.of.intertwiner}.
\end{remark}

An appropriate linear combination of $T_{\varepsilon}^{\alpha,\beta}$ has a finite-dimensional image under certain integral condition of parameters $ \beta $.
The second main result is the determination of this image.
For $p,q \in \Z_{\geq 0}$ with $p+q = n$, we define
\begin{equation*}%\label{eq:defcalE}
	\calE_{p,q} \coloneqq \{ \varepsilon \in \{-1,1\}^{n}\mid \#\{k \mid \varepsilon_{k} = 1\} = p, \:  \#\{ k \mid \varepsilon_{k} = -1\} = q \}.
\end{equation*}	

\begin{definition}[Definition \ref{Def:Tpq}]
Suppose that $\alpha \in \C $ and $\beta = 2\betam  \; (m \in \Z^{n}) $ satisfy \eqref{eq:Introrevised-convergence-region}.  
For $p,q \in \Z_{\geq 0}$ with $p+q = n$, we define $ 
	T_{p,q}^{\alpha, 2\betam}
	\colon \Iinfty^{G}_{P}(\chi_{\alpha}) \to \Iinfty^{H}_{B_{H}}(\eta_{-2\betam}) 
$ by 
\begin{equation}\label{eq:defTpqIntro}
	T_{p,q}^{\alpha,2\betam} \coloneqq \sum_{\varepsilon \in \calE_{p,q}} \prod_{k=1}^{n} (\varepsilon_{1}\varepsilon_{2} \dots \varepsilon_{k})^{\betam_{k} } T_{\varepsilon}^{\alpha,\beta},
\end{equation}
where $T_{\varepsilon}^{\alpha,\beta}$ is the intertwiner given in \eqref{eq:TSignIntro}.  
\end{definition}

\begin{theorem}[Theorem \ref{Thm:FinImage}]\label{Thm:IntroFinImage}
Assume that $\alpha \in \C $ and $\beta = 2\betam  \; (m \in \Z^{n}) $ are in the region of the convergence \eqref{eq:Introrevised-convergence-region}.
Then, for $p,q \in \Z_{\geq 0}$ with $p+q = n$, the image of $T_{p,q}^{\alpha,\beta}$ of \eqref{eq:defTpqIntro} is
finite-dimensional and can be extends to a representation of
a complexification $H_{\C}$ of $H$, which are given in the following table:
\begin{equation*}
\begin{array}{c|ccc}
%\hline 
\F & \R & \C & \bbH \\ \hline
H_{\C} \smallvstrut & \GL_{n}(\C) & \GL_{n}(\C)^{2}  & \GL_{2n}(\C).
%\\ \hline
\end{array}
\end{equation*}
Then, as a representation of $H_{\C}$, the finite-dimensional image mentioned above is given in the following table:
\begin{align*}
&
\begin{array}{c|ccc}
\F& \R & \C & \bbH 
\\ \hline
\Im(T_{p,q}^{\alpha,\beta}) \smallvstrut & V_{2 \widetilde m}^* & V_{\widetilde m}^*\boxtimes V_{\widetilde m} & V_{(\widetilde m,\widetilde m)}^* ,
\end{array}
\\
& \qquad \: \textrm{where }\widetilde{m} _{i}=\sum_{k=i}^{n} m_{k},  \:
 (\widetilde{m},\widetilde{m}) =(\widetilde{m}_1,\widetilde{m}_1,\ldots,\widetilde{m}_n,\widetilde{m}_n),
\end{align*}
and $V_{\lambda}$ is the irreducible representation of $ \GL_n(\C) $ (or $ \GL_{2 n}(\C) $ depending on $ \F $) 
with highest weight $\lambda $,
and $V_{\lambda}^{*}$ denotes its dual.
\end{theorem}

\subsection{Related works}

Finally, we would like to mention related works in the literature.  
Although there are so many important related works, we only quote the most relevant ones.  

As mentioned before, the construction of integral intertwining operators from relative invariants was used by Nishiyama and {\O}rsted~\cite{Nishiyama.Orsted.2018} for the pair $(G,H) =(\Sp_{n}(\R), \GL_{n}(\R) )$, where the parabolic subgroup $Q$ of $H$ is a maximal parabolic subgroup.
In the present article, we consider the minimal parabolic subgroup $B_{H} \subset H$, which yield a larger family of finite-dimensional images of the operator. 
These results are extended uniformly to the $\F =\C, \bbH$ cases in this article.

Intertwining operators between the (degenerate) principal series representations are called symmetry breaking operators. Kobayashi and Speh~\cite{Kobayashi.Speh.2015} gave a complete
classification of symmetry breaking operators for spherical principal series representations of a pair of real rank-one orthogonal groups.
Moreover, M\"ollers, {\O}rsted, and Oshima~\cite{MOO.2016}
constructed meromorphic families of integral intertwining operators for symmetric pairs in the case where the parabolic subgroup $Q$ of $H$ is given by the intersection $Q = H \cap P $ with the parabolic subgroup $P $ of $G$. 
So their results does not directly apply because $H \cap P =H$ in our setting.

The use of relative invariants is also at the heart of our construction. In the
context of prehomogeneous zeta functions, Fumihiro Sato~\cite{Sato.2006}
related their functional equations to intertwining operators for
degenerate principal series representations of general linear groups $\GL_{n}$. On the other hand, there exists a work of Nishiyama, {\O}rsted, and Wachi~\cite{NOW.2019} on enhanced zeta distributions and their Fourier functional equations,
in which the symplectic group $\Sp_{2 n}(\R)$ and the space of symmetric matrices $\Sym_{n}(\R)$ are considered.

\subsection{Organization of the article}

In Section \ref{Section-Preliminary}, we fix some notations and prove that the representation $(H,V)$ of \eqref{eq:PreHomIntro} is prehomogeneous.
%In Section \ref{Sect:CpxPreHom}, 
In Section \ref{Sec:BasicRelInv}, we provide complexifications $(H_{\C},V_{\C})$ of $(H,V)$. After that, we determine basic relative invariants of $(H_{\C},V_{\C})$ and its restrictions to $V$ in the same section.
In Section \ref{sec:operators}, we provide some properties of a kernel $K_{\varepsilon}^{\alpha,\beta}$ in \eqref{eq:IntroKernelSign}, which is used for the construction of the intertwining operators.
In Sections \ref{sec:abs.convergence.intertwiner} and \ref{sec:finite-images},
we prove Theorems \ref{Thm:IntroIntertwinerSmooth} and \ref{Thm:IntroFinImage}, respectively.

\subsection{AI statement}

Discussions with AI (OpenAI, Chat-GPT-Sol) are really helpful to write this paper.  
We use AI to compile our seminar notes and ask some suggestions.  
The suggestions about the convergence of the intertwiners are most useful, but after all, we adopted shorter and more efficient proofs of ours in this paper.

\section{Preliminaries}\label{Section-Preliminary}

In this section, 
we fix some notations and prove that the representation $(H,V)$ defined in \eqref{eq:PreHomIntro} is prehomogeneous.

\subsection{Symmetric pair $(G,H)$}
Let
$
\F=\R,\C$ and $\bbH,
$
respectively, 
and write $x\mapsto\overline{x}$ for the 
conjugation of $\F $, and put 
$
 A^*={}^{t}\!\overline A.
$ 
In the case of $ \F = \R $, the conjugation is trivial so that $ A^* = \transpose{A} $.  
We define a real reductive group $ G $ by
\begin{equation}\label{eq:defGFandJ}
G = \{ g \in \GL_{2 n}(\F) \mid g^* J g = J \}, \qquad 
J = \begin{pmatrix}
        0 & \unitmatrix_n \\ - \unitmatrix_n & 0
    \end{pmatrix} .
\end{equation}
Namely, $G$ is the isometry group of 
a skew Hermitian form $\LL u, v \RR = u^* J v$.
Let 
\begin{equation*}
	W^{+} \coloneq \F^{n} \oplus 0 \subset \F^{2n}, \qquad 
	W^{-} \coloneq 0 \oplus \F^{n}  \subset \F^{2n}
\end{equation*}
be a pair of the opposite Lagrangian subspaces (i.e., a maximal isotropic subspaces) of $\F^{2n}$,
and $ P \coloneqq \Stab_G(W^+) $ the Siegel parabolic subgroup of $G$.
Then 
\begin{equation*}
H = \{ g \in P \mid g(W^{\pm}) \subset W^{\pm} \} = \Stab_G(W^+) \cap \Stab_G(W^-)  \simeq \GL_n(\F)
\end{equation*}
is a Levi subgroup of $ P $.    
Let us denote the Levi decomposition by $ P = H \ltimes U $ with the unipotent radical $ U $.  
Let $\Mat_{n}(\F)$ be the space of $n\times n$ matrices, and set
\[
\Her_n(\F) = \{ z \in \Mat_n(\F) \mid z^* = z \} .
\]
Again, if $ \F = \R $, $ \Her_n(\F) = \Sym_n(\R) $, the space of symmetric matrices over $ \R $.  
The Lie algebra $ \lie{u} $ of $ U $ is isomorphic to $ \Her_n(\F) $ and, since $ \lie{u} $ is commutative, 
we also identify $ U $ with $ \lie{u} = \Her_n(\F) $ via the exponential map. 

\begin{remark}
The $ H $-orbit decomposition of the double flag variety $ \dblFV = H /B_H \times G /P $ 
can be identified with the $ B_H $-orbits on the flag variety $G/P$, namely we have an isomorphism 
\begin{equation*}%\label{eq:double-coset-reduction}
H \backslash
 (H /B_H \times G /P )
 \simeq B_H \backslash G /P ,
\end{equation*}
where $ B_H  $ is the upper triangular subgroup $ B_n(\F) $ of $ \GL_n(\F) \simeq H$.
Note that $ G/P $ is a Grassmannian of Hermitian Lagrangian spaces in $ \F^{2n} $.  
This reduction is also used in \cite{NT.2026}. 
\end{remark}

\subsection{Open Bruhat cell}
For $ a \in \GL_n(\F) $, we define an isomorphism
\begin{equation}\label{eq:common-levi-embedding}
 h \colon \GL_{n}(\bbF) \xrightarrow{\sim} H, \qquad
 h(a)=
 \begin{pmatrix}a&0\\0&(a^*)^{-1}\end{pmatrix} \in H
\end{equation}
by which we sometimes identify $a \in \GL_{n}(\bbF)$ with $a \in H \subset G$. 
The opposite nilradical $ U^- $ is also identified with $ \Her_n(\F) $ and we have the open embedding:
\begin{equation}\label{eq:common-open-cell}
\Her_{n}(\bbF) \simeq  U^- \longrightarrow G/P, \qquad
 z\longmapsto n^-(z) P, \qquad
 n^-(z)=\begin{pmatrix}\unitmatrix_n&0\\z&\unitmatrix_n\end{pmatrix}.
\end{equation}
Conjugation by \eqref{eq:common-levi-embedding} induces the adjoint action on $ \lie{u}^- = \Lie U^- $ by 
\begin{equation*}%\label{eq:common-open-cell-action}
H \simeq \GL_{n}(\F)  \leftaction \Her_{n}(\F) \simeq  \fu^{-} \simeq U^{-}, \qquad
a\cdot z = (a^*)^{-1} z a^{-1}.
\end{equation*}

\subsection{Associated prehomogeneous vector space}
In order to construct intertwiners, we consider the following representation of $\HB \coloneqq H \times B_{H}$:
\begin{equation}\label{eq:def-PreHomHBV}
\begin{aligned}
\HB \coloneqq H \times B_{H}
= \GL_n(\F) \times B_n(\F) 
&\leftaction V = \Her_n(\F) \times \Mat_n(\F) \simeq U^{-} \times \Mat_{n}(\bbF)
\\
(a,b) \cdot (z, y) & = ((a^*)^{-1} z a^{-1}, a y b^{-1}) .
\end{aligned}
\end{equation}

\begin{lemma}\label{Lem:HBV-prehom}
There exists an open $\HB$-orbit on the representation $V$ given in \eqref{eq:def-PreHomHBV}. Namely, 
$(\HB,V)$ is a real prehomogeneous vector space.
\end{lemma}

\begin{proof}
It follows from straightforward calculations that the stabilizer subgroup $\HB_{(\unitmatrix_{n}, \unitmatrix_{n} )}$ at $(\unitmatrix_{n}, \unitmatrix_{n} ) \in \Her_{n}(\bbF) \times \Mat_{n}(\bbF)$ in $\HB$ is given by
\begin{equation*}
	\HB_{(\unitmatrix_{n}, \unitmatrix_{n} )} = \{ (\diag(x_{1},\dots,x_{n}), \diag(x_{1},\dots,x_{n})) \in \GL_{n}(\F) \times B_{n}(\F) \mid |x_{1}| = \dots = |x_{n}| =1\},
\end{equation*}
where $|x| \coloneqq \sqrt{x \overline{x}} \in \R$.
Note that $\dim_{\R} \HB_{(\unitmatrix_{n}, \unitmatrix_{n} )} = n(\dim_{\R}\F -1)$.
Thus, we have
\begin{equation*}
\begin{split}
	\dim_{\R} V & = 
	\dim_{\R}\Her_{n}(\F) +  \dim_{\R}\Mat_{n}(\F) = 
	(\dim_{\R} B_{n}(\F) - \dim_{\R} \HB_{(\unitmatrix_{n}, \unitmatrix_{n} )})  + \dim_{\R}\GL_{n}(\F)  \\
	& = \dim_{\R} \HB - \dim_{\R} \HB_{(\unitmatrix_{n}, \unitmatrix_{n} )},
\end{split}
\end{equation*}
which completes the proof.
\end{proof}

\begin{remark}
We also give a parametrization of open orbits in $V$ (see Lemma \ref{Lem:open-orbits-signature-fiber}).
\end{remark}

We note that if $(\HB_{\C}, V_{\C})$ is a complexification of the representation $(\HB, V)$,
then $(\HB_{\C}, V_{\C})$ is automatically prehomogeneous because a complexification of any open orbit on $V$ (whose existence is guaranteed by Lemma \ref{Lem:HBV-prehom}) is open in $V_{\C}$.

%\section{Complexification of the real prehomogeneous vector space}\label{Sect:CpxPreHom}
%
%
%  
%In this subsection, we provide a complexification $(\HB_{\C}, V_{\C})$ of the prehomogeneous vector space $ (\HB, V) $ given in \eqref{eq:def-PreHomHBV} in the three cases $\F = \R,\C$ and $\bbH$,.
%and determine the basic relative invariants on $(\HB_{\C}, V_{\C})$ by applying the highest weight theory.

\section{Basic relative invariants}\label{Sec:BasicRelInv}
In this section, 
we first provide a complexification $(\HB_{\C}, V_{\C})$ of the prehomogeneous vector space $ (\HB, V) $ given in \eqref{eq:def-PreHomHBV}.
After that, we determine basic relative invariants of $V_{\C}$ and its restrictions to $V$, where
we call a nonzero polynomial $f\in\C[V_{\C}]$ a \emph{relative invariant} corresponding to a character $\chi_{f}$ of $\HB$ if we have
\begin{equation}\label{eq:def-relative-invariant}
 f(h^{-1} \cdot v)=\chi_{f}(h)f(v).
\end{equation}
Although this convention does not agree with the traditional one $ f(h \cdot v) = \chi_{f}(h)f(v) $,
we follow \eqref{eq:def-relative-invariant} because we use the highest weight theory.
We also call algebraically independent relative invariants $P_{1},\dots,P_{n}$ \emph{basic} if any relative invariant on $V_{\C}$ has the form $P_{1}^{m_{1}} \cdots P_{n}^{m_{n}}$ up to constant for some $(m_{1},\dots,m_{n}) \in \Z^{n} $.

To describe basic relative invariants using the highest weight theory, we need some notations.
%
%\subsection{Character of $\HB_{\C}$}\label{subSect:CharHB}
%In this subsection, we fix notation of the characters of $\HB_{\C}$.
Let
\begin{equation}\label{eq:def-varpi}
	\varpi_k = (1, \dots, 1, 0, \dots, 0) = (1^k, 0^{n - k}) \in \Z^n
\end{equation}  
be the $ k $-th fundamental weight of $ \gl_n(\C) $, and 
for $ \beta \in \Z^n $, we put
\begin{equation}\label{eq:def.tildebeta.betabeta}
\tildebeta \coloneqq (\tildebeta_{1}, \dots, \tildebeta_{n}) \coloneqq 
	\sum_{k = 1}^n \beta_k \varpi_k \in \Z^{n} , \quad \textrm{and} \quad (\beta,\beta) \coloneqq (\beta_{1},\beta_{1}, \dots, \beta_{n},\beta_{n}) \in \Z^{2n}.
\end{equation}
Then, $\beta \in \Z^{n}_{\geq 0}$ if and only if $\tildebeta \in \Lambda^{+}$, where  
\begin{align}\label{eq:Lambda}
\Lambda \coloneqq \{ \lambda = (\lambda_1, \dots, \lambda_n) \in \Z^n \mid \lambda_1 \geq \lambda_2 \geq \cdots \geq \lambda_n \}, 
\qquad
\Lambda^+  \coloneqq \{ \lambda \in \Lambda \mid \lambda_n \geq 0 \}.
\end{align}
Let $ V_{\lambda} $ be the irreducible 
%finite-dimensional 
representation of $ \GL_n(\C) $ with highest weight $ \lambda \in \Lambda $.

\subsection{Case \caseR} 
In this subsection, we treat the case where $ \F = \R $.

\subsubsection{Complexification}

In the case where $ \F = \R $, 
$ \HB = \GL_n(\R) \times B_n(\R) $ and 
$ V = \Sym_n(\R) \times \Mat_n(\R) $ by \eqref{eq:def-PreHomHBV}.  
Therefore, a straightforward complexification $(\HB_{\C}, V_{\C})$ is given as
\begin{equation}\label{eq:Cfied-pv-action.sym.CaseR-Unn}
\begin{aligned}
&
\HB_\C = \GL_n(\C) \times B_n(\C)
\leftaction V_\C = \Sym_n(\C) \times \Mat_n(\C), \quad 
\\
& \qquad\qquad
(a, b) (z, y) = (\transpose{a}^{-1} z a^{-1}, a y b^{-1}) .
\end{aligned}
\end{equation}

\subsubsection{Basic relative invariants}
Let us determine basic relative invariants of \eqref{eq:Cfied-pv-action.sym.CaseR-Unn}.
First, we analyze the structure of the polynomial ring $\C[V_{\C}] = \C[\Sym_{n}(\C) \times \Mat_{n}(\C)]$ as a representation of general linear groups.

\begin{lemma}\label{lemma:decomp.Sym.tensor.Mat}
Consider an action of $\GL_{n}(\C)^{3} $ on $ V_\C = \Sym_{n}(\C) \times \Mat_{n}(\C)$ given by 
\begin{equation*}
(g,h,b) \cdot (z,y)
= (\transpose{g}^{-1} z g^{-1}, h y b^{-1}).
\end{equation*}
Then, as a representation of $ \GL_n(\C)^3 $,  we have the irreducible decomposition 
\begin{equation}\label{eq:Func(Sym-M)}
\C[\Sym_{n}(\C) \times \Mat_{n}(\C)] 
\simeq 
\bigoplus_{\lambda, \mu \in \Lambda^+}
V_{2\lambda} \boxtimes V_{\mu}^{*} \boxtimes V_{\mu}.
\end{equation}
\end{lemma}

\begin{proof}
We only need to know the $ \GL_n(\C) $-module  structure of $ \C[\Sym_n(\C)] $ and $ \C[\Mat_n(\C)] $, which is well known.  
See \cite[Thm.~3.1, and 2.1.2]{Howe.SchurLecture.1995} for example.
\end{proof}

For $ \alpha \in \Z $ and $ \beta \in \Z^n $, 
we define a character ${\det}^{\alpha} \boxtimes \Delta^{\beta}$ of $ \HB_\C = \GL_n(\C) \times B_n(\C) $ by 
\begin{equation}\label{eq:char.HB.R}
\begin{split}
({\det}^{\alpha} \boxtimes \Delta^{\beta}) (a, b) & \coloneqq (\det a)^\alpha  \Delta^{\beta}(b) 
\coloneqq  (\det a)^\alpha \Delta_{1}^{\beta_1}(b) \Delta_{2}^{\beta_2}(b) \dots \Delta_{n}^{\beta_n}(b)  \\
&= (\det a)^\alpha b_{11}^{\tildebeta_1}b_{22}^{\tildebeta_2} \cdots b_{nn}^{\tildebeta_n},\end{split}
\end{equation}
where 
$\Delta_{k}(b)$ is the $k$-th principal minor, $\tildebeta$ is given in \eqref{eq:def.tildebeta.betabeta}, 
and $b_{ij}$ is the $(i,j)$-th entry of $b \in B_{n}(\C)$.

\begin{lemma}\label{Lem:relinv-CaseR}
Let $ f \in \C[\Sym_{n}(\C) \times \Mat_{n}(\C)] $ be a non-zero relative invariant of $ \HB_\C = \GL_n(\C) \times B_n(\C)$.
Then the character $ {\det}^{\alpha} \boxtimes \Delta^{\beta} $ corresponding to $f$ satisfies
\begin{equation}\label{condition-of-characters.in.VC.CaseR}
	\alpha \varpi_{n} + \tildebeta \in 2 \Z_{\geq 0}, \quad \textrm{and} \quad \tildebeta \in \Lambda^{+} .
\end{equation}
\end{lemma}

\begin{proof}
Note that we regard $\HB_{\C} \subset \GL_{n}(\C)^{3}$ by the embedding
\begin{equation*}
	\HB_{\C} = \GL_n(\C) \times B_n(\C) \hookrightarrow \GL_{n}(\C)^{3}, \qquad (a,b) \mapsto (a,a,b).
\end{equation*}
Thus, if the irreducible $\GL_{n}(\C)^{3}$-component 
\begin{equation*}
	V_{2\lambda} \boxtimes V_{\mu}^{*} \boxtimes V_{\mu} \subset  
 \C[\Sym_{n}(\C) \times \Mat_{n}(\C)]
\end{equation*}
in \eqref{eq:Func(Sym-M)}  
has a relative invariant for the $\HB_{\C}$-action, 
there exist $\alpha \in \Z$ and $\beta \in \Z^{n}$ satisfying
\begin{equation*}
	(\det)^{\alpha} \subset V_{2\lambda} \otimes V_{\mu}^{*},
	\qquad \textrm{ and } \qquad \Delta^{\beta} \subset  V_{\mu}
\end{equation*}  
as representations of $\GL_{n}(\C) \subset \HB_{\C}$ and $B_{n}(\C) \subset \HB_{\C}$, respectively.
Note that
\begin{equation*}%\label{eq:lambda=mu+alpha}
(\det)^{\alpha} \subset V_{2\lambda} \otimes V_{\mu}^{*} 
\iff (\det)^{\alpha} \otimes V_{\mu} \simeq V_{2\lambda} 
\iff  \alpha \varpi_n + \mu = 2 \lambda  
\end{equation*}
and that
\begin{equation*}
	\Delta^{\beta} \subset  V_{\mu} \quad \iff \quad \tildebeta = \mu.
\end{equation*} 
Thus, if $ V_{2\lambda} \boxtimes V_{\mu}^{*} \boxtimes V_{\mu}$ contains a relative invariant $f$, 
we have $ \tildebeta = \mu \in \Lambda^+ $ and
$ \alpha \varpi_n + \tildebeta = 2 \lambda \in 2 \Lambda^+ $, which completes the proof.
\end{proof}

Define polynomials on $V_{\C} = \Sym_n(\C) \times \Mat_n(\C)$ by
\begin{equation}\label{eq:basic.relative.invariants.sym-CaseR}
D(z, y) = \det z, \quad
E(z, y) = \det y, \quad 
P_k(z, y) = \Delta_k(\transpose{y} z y) \:\: (1 \leq k \leq n). 
\end{equation}

\begin{corollary}\label{Cor:BasicR}
The basic relative invariants of 
%the complex prehomogeneous space 
$(\HB_{\C}, V_{\C})$ in \eqref{eq:Cfied-pv-action.sym.CaseR-Unn} are
given by \eqref{eq:basic.relative.invariants.sym-CaseR}.
\end{corollary}

\begin{proof}
If $ {\det}^{\alpha} \boxtimes \Delta^{\beta} $ is the character corresponding to a non-zero relative invariant $f \in \C[\Sym_{n}(\C) \times \Mat_{n}(\C)]$, 
then $ \alpha $ and $ \beta $ must satisfy \eqref{condition-of-characters.in.VC.CaseR} by Lemma \ref{Lem:relinv-CaseR}.
Then, it follows that there exist nonnegative integers $ p, q, \ell_1, \ell_{2}, \dots, \ell_{n - 1} $ satisfying
\begin{equation*}%\label{eq:linear.decomp.of.character:CaseC-Unn}
(\alpha, \tildebeta) 
= p (2,0) + q (-1, \varpi_n)+ \sum_{k = 1}^{n - 1} \ell_k (0, 2\varpi_k) . 
\end{equation*}
Note that characters in the sum correspond to relative invariants given in  \eqref{eq:basic.relative.invariants.sym-CaseR}, which completes the proof.
\end{proof}

\subsubsection{Real relative invariants}
Recall that the embedding $V \hookrightarrow V_{\C}$ is given by
\begin{equation*}
\Sym_n(\R) \times \Mat_n(\R) \to \Sym_n(\C) \times \Mat_{n}(\C) , \qquad 
(z, y) \mapsto (z, y) .
\end{equation*}
Thus, the restrictions of basic relative invariants of \eqref{eq:basic.relative.invariants.sym-CaseR} on $V_{\C}$ to $ V $ are literally the same:  
\begin{equation}\label{eq:real.basic.relative.invariants.Her-CaseR}	
D(z, y) = \det z, \quad
E(z, y) = \det y, \quad 
P_k(z, y) = \Delta_k(\transpose{y} z y) \:\: (1 \leq k \leq n). 
\end{equation}

\subsection{Case \caseC} 
In this subsection, we treat the case where $ \F = \C $.

\subsubsection{Complexification}

%In this case, 
%$ \HB = \GL_n(\C) \times B_n(\C) $ and 
%$ V = \Her_n(\C) \times \Mat_n(\C) $.  
Write $ B_n^+ = B_n^+(\C) $ and $ B_n^- = B_n^-(\C) $ for Borel subgroups of $ \GL_n(\C) $ consisting of upper and lower triangular matrices, respectively.  

\begin{definition}\label{Def-involutions-2024-11-01}
Define an involution (Galois action) $ \tau $ by 
\begin{equation*}
     \tau \colon 
     \GL_{n}(\C) \times \GL_{n}(\C)  \to  \GL_{n}(\C) \times \GL_{n}(\C), \qquad  
     (g,h)  \mapsto  ( (h^{*})^{-1} , (g^{*})^{-1} ),
\end{equation*}
which also induces an involution on $ B_{n}^{+} \times B_{n}^{-} $.
Note that the fixed points of $\tau$ are given by
\begin{equation*}
\begin{array}{cccccccc}
	\GL_{n}(\C) &\xrightarrow{\sim} &\big(\GL_{n}(\C)\times \GL_{n}(\C)\big)^{\tau}&&&
	B_{n}^{+} &\xrightarrow{\sim} &\big(B_{n}^{+}\times B_{n}^{-}\big)^{\tau}\\
	g & \mapsto & (g , (g^{*})^{-1}), &&& b & \mapsto & (b , (b^{*})^{-1}).
\end{array}
\end{equation*}
We also define involutions
\begin{equation}\label{eq:InvEtaC}
     \eta \colon  
     \Mat_{n}(\C)  \to  \Mat_{n}(\C), \qquad
     Z  \mapsto  Z^{*}, \qquad 
     \Mat_{n}(\C)^{\eta} \simeq \Her_{n}(\C),
\end{equation}
and
\begin{equation}\label{eq:InvEpsilonC}
\begin{aligned}
&
     \varepsilon \colon 
     \Mat_{n}(\C)^{2}  \to  \Mat_{n}(\C)^{2}, \quad
     (Y,W)  \mapsto  (W^{*} , Y^{*} ), \quad 
\\
&
     \big(\Mat_{n}(\C)^{2}\big)^{\varepsilon} =  \{(Y,Y^{*}) \mid Y \in \Mat_{n}(\C) \} \simeq \Mat_{n}(\C).
\end{aligned}
\end{equation}
\end{definition}

Define an action of $ \HB_\C = \GL_{n}(\C)^{2} \times (B_{n}^{+} \times B_{n}^{-})$ on $ V_\C = \Mat_{n}(\C)^{3}$ by
\begin{equation}\label{eq:action.of.Cfied.PV.CaseC-Unn}
\left( (g,h) , (b,c) \right) \cdot (Z, W, Y)
\coloneqq 
(c W h^{-1},  h Z g^{-1}, g Y b^{-1}).
\end{equation}

\begin{lemma}
Let the involution $\varepsilon$ of $ \Mat_{n}(\C)^2 $ defined in \eqref{eq:InvEpsilonC} act on the first and third components of $\Mat_{n}(\C)^{3}$, 
and $\eta$ of \eqref{eq:InvEtaC} act on the second component, respectively.
Then, we have a commutative diagram
    \begin{equation*}
        \xymatrix{
        \GL_{n}(\C)^{2} \times (B_{n}^{+} \times B_{n}^{-}) \times \Mat_{n}(\C)^{3}
        \ar[rr]^-{\;\;action\;\;}
        \ar[d]^-{\tau \times \tau \times (\varepsilon, \eta)}
        & &
        \Mat_{n}(\C)^{3}
        \ar[d]^-{(\varepsilon, \eta)}
        \\
        \GL_{n}(\C)^{2} \times (B_{n}^{+} \times B_{n}^{-}) \times \Mat_{n}(\C)^{3}
        \ar[rr]^-{\;\;action\;\;}
        & &
        \Mat_{n}(\C)^{3}.
        }
    \end{equation*}
In particular, $(\HB_{\C}, V_{\C})$ with the action \eqref{eq:action.of.Cfied.PV.CaseC-Unn} is a complexification of $(\HB,V)$ given in \eqref{eq:def-PreHomHBV}.
\end{lemma}

\begin{proof}
This follows from straightforward calculations.
\end{proof}

\subsubsection{Relative invariants}

\begin{lemma}\label{lemma:reps.GL.power.6}
    Consider an action of $\GL_{n}(\C)^{6}$ on $\Mat_{n}(\C)^3$ by 
    \begin{equation*}
        (g_{1},\dots,g_{6}) \cdot (W,Z,Y)
        =
        (g_{1} W g_{2}^{-1}, g_{3} Z g_{4}^{-1}, g_{5} Y g_{6}^{-1}).
    \end{equation*}
    Then, we have the irreducible decomposition of the polynomial representation of $ \GL_n(\C)^6 $ as 
    \begin{equation}\label{eq:Func(M3)} 
        \C[\Mat_{n}(\C)^{3}] 
        \simeq 
        \bigoplus_{\nu_{1},\nu_{2},\nu_{3} \in \Lambda^{+}}
        V_{\nu_{1}^{*}} \boxtimes V_{\nu_{1}} \boxtimes
        V_{\nu_{2}^{*}} \boxtimes V_{\nu_{2}} \boxtimes
        V_{\nu_{3}^{*}} \boxtimes V_{\nu_{3}} 
    \end{equation}
 ($g_{1}, g_{2}$ corresponds to $\nu_{1}^*, \nu_{1}$, and $g_{3}, g_{4}$ corresponds to $\nu_{2}^{*}, \nu_{2}, $ etc...), 
    where 
    $\Lambda^{+}$ is given in \eqref{eq:Lambda}
    and
    $
    \nu^{*}$ 
    is the highest weight of the dual representation $ V_{\nu}^* $.
\end{lemma}

\begin{proof}
This follows from the well-known formula of $ \GL_n \times \GL_m $-duality.  
See \cite[Thm.~2.1.2]{Howe.SchurLecture.1995} for example.
\end{proof}

For $ \alpha_{1},\alpha_{2} \in \Z $ and $ \beta , \gamma  \in \Z^n $, we define a character of 
$ \HB_\C = \GL_n(\C)^{2} \times (B_{n}^{+} \times B_{n}^{-})  $ by
\begin{equation}\label{eq:char.HB.C}
({\det}^{\alpha_{1}} \boxtimes {\det}^{\alpha_{2}} \boxtimes \Delta^{\beta} \boxtimes \Delta^{\gamma}) (g,h,b,c) = (\det g)^{\alpha_{1}} (\det h)^{\alpha_{2}}  \Delta^{\beta}(b) \Delta^{\gamma}(c).
\end{equation}

\begin{lemma}\label{Lem:relinv-CaseC}
Let $ f \in \C[\Mat_{n}(\C)^{3}] $ be a non-zero relative invariant of $ \HB_\C = B_{n}^{+} \times \GL_{n}(\C)^{2} \times B_{n}^{-} $.
Then the character $ \Delta^{\beta} \boxtimes {\det}^{\alpha_{1}} \boxtimes {\det}^{\alpha_{2}} \boxtimes \Delta^{\gamma} $ corresponding to $f$ satisfies
\begin{equation}\label{condition-of-characters.in.VC.CaseC-Unn}
\tildebeta, - \tildegamma \in \Lambda^+, \quad
\tildebeta + \alpha_{1} \varpi_{n} \in \Lambda^+, \quad
- \tildegamma - \alpha_{2} \varpi_{n} \in \Lambda^+, \quad
\tildebeta + \tildegamma + (\alpha_1 + \alpha_2) \varpi_n = 0 .
\end{equation}
\end{lemma}

\begin{proof}
Note that we regard $\HB_{\C} \subset \GL_{n}(\C)^{6}$ by the embedding
\begin{equation*}
	\HB_{\C} = B_{n}^{+} \times \GL_{n}(\C)^{2} \times B_{n}^{-} \hookrightarrow \GL_{n}(\C)^{6}, \qquad (b,(g_{1},g_{2}),c) \mapsto (c,g_{2},g_{2},g_{1},g_{1},b).
\end{equation*}
Thus, if the irreducible $\GL_{n}(\C)^{6}$-component 
\begin{equation*}
	V_{\nu_{1}^{*}} \boxtimes V_{\nu_{1}} \boxtimes
        V_{\nu_{2}^{*}} \boxtimes V_{\nu_{2}} \boxtimes
        V_{\nu_{3}^{*}} \boxtimes V_{\nu_{3}} \subset \C[\Mat_{n}(\C)]
\end{equation*}
in \eqref{eq:Func(M3)} 
has a relative invariant for the $ \HB_\C $-action, then 
there exist $\alpha_{1}, \alpha_{2} \in \Z$ and $\beta, \gamma \in \Z^{n}$
such that we have
\begin{equation*}
	\Delta^{\gamma} \subset V_{\nu_{1}^{*}}, \quad
	(\det)^{\alpha_{2}} \subset V_{\nu_{1}} \otimes V_{\nu_{2}^{*}}, \quad
	(\det)^{\alpha_{1}} \subset V_{\nu_{2}} \otimes V_{\nu_{3}^{*}}, \quad
	\Delta^{\beta} \subset V_{\nu_{3}}.
\end{equation*}
As in the proof of Lemma \ref{Lem:relinv-CaseR}, this implies that
\begin{equation*}
	\tildegamma = - \nu_{1},  \quad \alpha_{2}\varpi_{n} + \nu_{2} = \nu_{1}, \quad \alpha_{1}\varpi_{n} + \nu_{3} = \nu_{2}, \quad \tildebeta = \nu_{3},
\end{equation*}
which completes the proof.
\end{proof}

For $(W,Z,Y) \in \Mat_{n}(\C)^{3} = V_{\C} $, define polynomials  on $V_{\C}$ by
\begin{equation}\label{eq:basic.relative.invariants.sym-CaseC}
D = \det Z, \quad
E_{1} = \det Y, \quad 
E_{2}= \det W, \quad 
P_{k} = \Delta_{k}(WZY) \:\:\: (1 \leq k \leq n). 
\end{equation}

\begin{corollary}\label{Cor:BasicC}
The basic relative invariants of the prehomogeneous vector space 
$(\HB_{\C}, V_{\C})$ in \eqref{eq:action.of.Cfied.PV.CaseC-Unn} are 
$ D, E_{1}, E_{2}, P_{k} \;  (1 \leq k \leq n - 1) $ 
given by \eqref{eq:basic.relative.invariants.sym-CaseC}.
%The basic relative invariants of the complex prehomogeneous space $(\HB_{\C}, V_{\C})$ in \S \ref{subSec:C-fyRealPreHom} are
%given by \eqref{eq:basic.relative.invariants.sym-CaseC}.
\end{corollary}

\begin{proof}
If $ \Delta^{\beta} \boxtimes {\det}^{\alpha_{1}} \boxtimes {\det}^{\alpha_{2}} \boxtimes \Delta^{\gamma} $ is the character corresponding to a non-zero relative invariant $f \in \C[\Mat_{n}(\C)^{3}]$, 
we have \eqref{condition-of-characters.in.VC.CaseC-Unn} by Lemma \ref{Lem:relinv-CaseC}.
Then, it follows that there exist nonnegative integers $ p, q, r, (\ell_1, \dots, \ell_{n - 1}) $ satisfying
\begin{equation*}%\label{eq:linear.decomp.of.character:CaseC-Unn}
(\tildegamma, \alpha, \tildebeta) 
= p (0, (1, -1), 0) + q (0, (-1, 0), \varpi_n) + r (- \varpi_n, (0, 1), 0) + \sum_{k = 1}^{n - 1} \ell_k (-\varpi_k, 0, \varpi_k) . 
\end{equation*}
Note that characters in the sum correspond to relative invariants given in  \eqref{eq:basic.relative.invariants.sym-CaseC}, which completes the proof.
\end{proof}

\subsubsection{Real relative invariants}
Recall that the embedding $V \hookrightarrow V_{\C}$ is given by
\begin{equation*}
\Her_n(\C) \times \Mat_n(\C) \to \Mat_n(\C)^3 , \qquad 
(z, y) \mapsto (y^*, z, y) .
\end{equation*}
Thus, the restrictions of basic relative invariants of \eqref{eq:basic.relative.invariants.sym-CaseC} on $V_{\C}$ to $ V $ are given by  
\begin{equation}\label{eq:real.basic.relative.invariants.Her-CaseC}	
D(z, y) = \det z, \quad 
E_1(z, y) = \det y, \quad
E_2(z, y) = \conjugate{\det y}, \quad
P_k(z, y) = \Delta_k(y^* z y).
\end{equation}

\subsection{Case \caseH} 
In this subsection, we treat the case where $ \F = \bbH $.

\subsubsection{Complexification}

Recall that we denote $\HB = \GL_n(\bbH)\times B_n(\bbH)$ and $V= \Her_n(\bbH)\times\Mat_n(\bbH)$ when $ \F = \bbH $ (see \eqref{eq:def-PreHomHBV}).

\begin{definition}\label{Def:H-involution}
Define an involution (Galois action) on $\Mat_{2n}(\C)$ by
\begin{equation*}
	\varepsilon \colon \Mat_{2n}(\C) \to \Mat_{2n}(\C), \quad \varepsilon(X)\coloneqq X^{*}, \quad  \Mat_{2n}(\C)^{\varepsilon} = \Her_{2n}(\C).
\end{equation*}
By using $J$ given in \eqref{eq:defGFandJ},
we also define another Galois involution on $\Mat_{2n}(\C)$ by
\begin{equation*}
	\sigma \colon \Mat_{2n}(\C) \to \Mat_{2n}(\C), \quad \sigma(X) \coloneqq J \overline{X} J^{-1}, \quad  \Mat_{2n}(\C)^{\sigma}=
	\left\{
        \begin{pmatrix}
        y_1 & -\overline{y_2} \\ y_2 & \overline{y_1}
    \end{pmatrix} \mid y_1, y_2 \in \Mat_n(\C)
    \right\}.
\end{equation*}
\end{definition}

Note that $\Mat_{2n}(\C)^{\sigma}$ coincides with the image of the usual embedding $\Mat_{n}(\bbH) \hookrightarrow \Mat_{2n}(\C)$.
Namely, if we write the embedding as 
\begin{equation}\label{eq:def-zeta}
	\zeta \colon \Mat_{n}(\bbH) \hookrightarrow \Mat_{2n}(\C), \qquad X = A +jB \mapsto \begin{pmatrix}
		A & -\overline{B} \\ B & \overline{A}
	\end{pmatrix}\quad (\textrm{where }A,B \in \Mat_{n}(\C)), 
\end{equation}
then, there is an isomorphism of \emph{real} vector spaces
\begin{equation}\label{eq:zeta-M=Y}
    \zeta: \Mat_n(\bbH) \xrightarrow{\;\sim\;} \Mat_{2 n}(\C)^{\sigma}.
\end{equation}
Thus, we identify $ \Mat_n(\bbH) $ with a real form of $ \Mat_{2 n}(\C) $ fixed by the Galois involution $ \sigma $.  
The map $ \zeta $ also induces an isomorphism (again over $ \R $)
\begin{equation*}
	\zeta \colon \Her_{n}(\bbH)   \xrightarrow{\sim}
	\left\{
	\begin{pmatrix}
        z_1 & -\overline{z_2} \\ z_2 & \overline{z_1}
    \end{pmatrix} \mid
    \begin{array}{c}
    	z_1 \in \Her_{n}(\C) \\
    	z_2 \in \Alt_n(\C)
    \end{array}  
    \right\} = \Mat_{2 n}(\C)^{\sigma, \ee} \coloneqq (\Mat_{2 n}(\C)^{\sigma})^\ee.
\end{equation*}
Note that $ \ee $ and $ \sigma $ are commutative and $ \tau := \ee \circ \sigma $ also defines an involution
$\tau \colon \Mat_{2n}(\C) \to \Mat_{2n}(\C)$.  It can be described explicitly as 
\begin{equation}\label{eq:def-tau=sigma-epsilon}
	\tau(X) = \ee \sigma(X) = J{}^{t}XJ^{-1},
	\quad
	\Mat_{2n}(\C)^{\tau} = \left\{\begin{pmatrix}
        z_1 & z_2 \\ z_3 & \transpose{z_1}
    \end{pmatrix} \mid \begin{array}{c}
    	z_1 \in \Mat_n(\C) \\
    	z_2, z_3 \in \Alt_n(\C)
    \end{array} \right\}.
\end{equation}
Since $ \Her_{n}(\bbH) = (\Mat_{2n}(\C)^{\tau})^{\sigma} $, we conclude $ \Mat_{2n}(\C)^{\tau} $ is a complexification of $ \Her_{n}(\bbH) $ by the Galois conjugation $ \sigma $.
Moreover, $\sigma$ also defines complexifications of $\GL_{n}(\bbH)$ and $B_{n}(\bbH)$:
\begin{equation*}
	\GL_{n}(\bbH) \xrightarrow{\sim} \GL_{2n}(\C)^{\sigma}, \qquad g =g_{1} + j g_{2} \mapsto 	\begin{pmatrix}
        g_1 & -\overline{g_2} \\ g_2 & \overline{g_1}
    \end{pmatrix},
\end{equation*}
which induces
\begin{equation}\label{eq:def-B(H)C}
	B_{n}(\bbH) \xrightarrow{\sim} \big(B_{n}(\bbH)_{\C}\big)^{\sigma}, \:\: \textrm{where }B_{n}(\bbH)_{\C}\coloneqq \left\{ \begin{pmatrix}
        a & b \\ c & d
    \end{pmatrix} \in \GL_{2 n}(\C) \mid a,b,c,d\in B_{n}(\C)\right\}.
\end{equation}

\begin{lemma}
The subgroup $B_{n}(\bbH)_{\C} \subset \GL_{2n}(\C)$ given in \eqref{eq:def-B(H)C} is conjugate to the parabolic subgroup $P_{(2^{n})} \subset \GL_{2n}(\C)$ corresponding to the partition $2n= 2 + 2+ \dots +2$.
\end{lemma}

\begin{proof}
Define $W_{k} \coloneqq \cspan{\eb_1, \dots, \eb_k } \oplus \cspan{\eb_{n+1}, \dots, \eb_{n+k} }$,
where $ \eb_k $ is the $ k $-th standard basis vector in $ \C^{2n} $.
Then, we have $B_{n}(\bbH)_{\C} = \Stab_{\GL_{2n}(\C)}(W_{1} \subset \dots \subset W_{n}) \simeq P_{(2^{n})}$,
which completes the proof.
\end{proof}

\begin{lemma}
    Define an action of $ \GL_{2n}(\C) \times B_{n}(\bbH)_{\C}$ on $ \Mat_{2n}(\C)^{\tau} \times  \Mat_{2n}(\C)$ by
    \begin{equation}\label{eq:action.of.Cfied.PV.CaseH}
        (g,b) \cdot (Z,Y) = (\tau(g)^{-1}Z g^{-1}, g Y b^{-1}).
    \end{equation}
    Then, we have a commutative diagram
    \begin{equation*}
        \xymatrix{
         \GL_{2n}(\C) \times B_{n}(\bbH)_{\C} \times \Mat_{2n}(\C)^{\tau} \times  \Mat_{2n}(\C)
        \ar[rr]^-{action}
        \ar[d]^-{\sigma \times \sigma \times \sigma \times \sigma}
        & &
       \Mat_{2n}(\C)^{\tau} \times  \Mat_{2n}(\C)
        \ar[d]^-{\sigma \times \sigma}
        \\
         \GL_{2n}(\C) \times B_{n}(\bbH)_{\C} \times \Mat_{2n}(\C)^{\tau} \times  \Mat_{2n}(\C)
        \ar[rr]^-{action}
        & &
        \Mat_{2n}(\C)^{\tau} \times  \Mat_{2n}(\C).
        }
    \end{equation*}
\end{lemma}

\begin{proof}
This is a consequence of the commutativity $\sigma \tau=\tau \sigma$, which we have already mentioned.
\end{proof}

Thus, the representation \eqref{eq:action.of.Cfied.PV.CaseH} is a complexification of 
\begin{equation*}
	\GL_{2n}(\bbH) \times B_{n}(\bbH) \simeq \GL_{2n}(\C)^{\sigma} \times B_{n}(\bbH)_{\C}^{\sigma} \leftaction \Her_{n}(\bbH) \times \Mat_{2n}(\bbH) \simeq
	\Mat_{2n}(\C)^{\tau,\sigma} \times  \Mat_{2n}(\C)^{\sigma}.
\end{equation*}
For the later use, we give another more natural complexification.

\begin{lemma}
We have an isomorphism as a $\GL_{2 n}(\C)$-module:
\begin{equation*}
    \Mat_{2 n}(\C)^{\tau} \xrightarrow{\;\sim\;} \Alt_{2 n}(\C), \quad X \mapsto  J X ,
\end{equation*}
where $ \GL_{2 n}(\C) $ acts on $ \Alt_{2 n}(\C) $ by $\transpose{g}^{-1} A g^{-1} $ and 
it acts on $ \Mat_{2 n}(\C)^{\tau} $ by $  \tau(g)^{-1} X g^{-1} $.  
\end{lemma}

\begin{proof}
Recall that $J$ is given in \eqref{eq:defGFandJ}. Then, we have
\begin{equation*}
J 
    \begin{pmatrix}
        a & b \\ c & {}^{t}a
    \end{pmatrix}
=
    \begin{pmatrix}
        0 & \unitmatrix_n \\ -\unitmatrix_n & 0
    \end{pmatrix}
    \begin{pmatrix}
        a & b \\ c & {}^{t}a
    \end{pmatrix}
    =
    \begin{pmatrix}
c & \transpose{a} \\
-a & -b
    \end{pmatrix}    
    \in \Alt_{2 n}(\C)
\end{equation*}
and
\begin{equation*}
    g \cdot (JX) = 
    \transpose{g}^{-1} (J X)  g^{-1} 
    =
J (J^{-1} \transpose{g}^{-1} J) X  g^{-1}
    =
J (\tau(g)^{-1} X  g^{-1})
	=
   J( g \cdot X) ,
\end{equation*}
which completes the proof.
\end{proof}

Thus, we can (and do) take a complexification 
\begin{equation}\label{eq:Prehom-H-Complexification}
\begin{aligned}
\HB_{\C} &= \GL_{2n}(\C) \times P_{(2^{n})} \leftaction V_{\C} = \Alt_{2n}(\C) \times \Mat_{2n}(\C), \:
\\ & \qquad \qquad
(g, b) \cdot (Z, Y) = (\transpose{g}^{-1} Z g^{-1}, g Y b^{-1})
\end{aligned}
\end{equation}
of the real prehomogeneous space \eqref{eq:def-PreHomHBV} in Case \caseH.

\subsubsection{Relative invariants}

\begin{lemma}\label{lemma:reps.GL.Alt.M}
Consider the action of $ \GL_{2 n}(\C)^3 $ on $ \Alt_{2 n}(\C) \times \Mat_{2 n}(\C) $ given by 
\begin{equation*}
(g, h, b) \cdot (Z, Y) = (\transpose{g}^{-1} Z g^{-1}, h Y b^{-1}) .
\end{equation*}
Then, we have 
\begin{equation}\label{eq:Func(Alt-M)} 
\C[\Alt_{2 n}(\C) \times \Mat_{2 n}(\C)] \simeq \bigoplus_{\lambda \in \Lambda_n^+} \bigoplus_{\mu \in \Lambda_{2 n}^+} V_{(\lambda, \lambda)} \boxtimes V_{\mu}^* \boxtimes V_{\mu} .
\end{equation}
\end{lemma}

\begin{proof}
We only need to know the $ \GL_{2n}(\C) $-module  structure of $ \C[\Alt_{2n}(\C)] $ and $ \C[\Mat_{2n}(\C)] $, which is well known.  
See \cite[Thm.~3.8.1, and 2.1.2]{Howe.SchurLecture.1995} for example.
\end{proof}

For $ \alpha \in \Z $ and $ \beta \in \Z^n $, define a character of
$ \HB_\C = \GL_{2n}(\C) \times P_{(2^{n})}  $ by
\begin{equation}\label{eq:char.HB.H}
({\det}^{\alpha} \boxtimes \Delta^{\beta})(g,b) =
(\det g)^{\alpha}  \Delta^{\beta}(b) =  (\det g)^{\alpha}\prod_{k = 1}^n \Delta_{2 k}^{\beta_k}(b) = (\det g)^{\alpha} \prod_{k = 1}^n (\det B_{k})^{\tildebeta_k},
\end{equation}
where $B_{k} \in \GL_{2}(\C)$ is the $k$-th block diagonal component of $b \in P_{(2^{n})}$.

\begin{lemma}\label{Lem:relinv-CaseH}
Let $ f \in \C[\Alt_{2n}(\C) \times \Mat_{2n}(\C)] $ be a non-zero relative invariant of $ \HB_\C = \GL_{2n}(\C) \times P_{(2^{n})}$.
Then the character $ {\det}^{\alpha} \boxtimes \Delta^{\beta} $ corresponding to $f$ satisfies
\begin{equation}\label{condition-of-characters.in.VC.CaseH}
	\alpha \varpi_{n} + \tildebeta \in \Lambda^+_{n}, \qquad \textrm{and} \qquad 
	\beta \in \Z_{\geq 0}^{n}.
\end{equation}
\end{lemma}

\begin{proof}
Note that we regard $\HB_{\C} \subset \GL_{2n}(\C)^{3}$ by the embedding
\begin{equation*}
	\HB_{\C} = \GL_{2n}(\C) \times P_{(2^{n})} \hookrightarrow \GL_{n}(\C)^{3}, \qquad (g,b) \mapsto (g,g,b).
\end{equation*}
Thus, if the irreducible $\GL_{2n}(\C)^{3}$-component 
\begin{equation*}
	V_{(\lambda, \lambda)} \boxtimes V_{\mu}^* \boxtimes V_{\mu} \subset  
	\C[\Alt_{2 n}(\C) \times \Mat_{2 n}(\C)]
\end{equation*}
in \eqref{eq:Func(Alt-M)}  
has a relative invariant for the $\HB_{\C}$-action,
there exist $\alpha \in \Z$ and $\beta \in \Z^{n}$ satisfying
\begin{equation*}
	(\det)^{\alpha} \subset V_{(\lambda,\lambda)} \otimes V_{\mu}^{*},
	\qquad \textrm{ and } \qquad \Delta^{\beta} \subset  V_{\mu}
\end{equation*}  
as representations of $\GL_{2n}(\C) \subset \HB_{\C}$ and $P_{(2^{n})} \subset \HB_{\C}$, respectively.
Note that
\begin{equation*}
(\det)^{\alpha} \subset V_{(\lambda,\lambda)} \otimes V_{\mu}^{*} 
\iff  \alpha \varpi_{2n} + \mu = (\lambda,\lambda)
\iff  (\alpha \varpi_{n},\alpha \varpi_{n}) + \mu = (\lambda,\lambda)
\end{equation*}
and that
\begin{equation*}
	\Delta^{\beta} \subset  V_{\mu} \quad \iff \quad (\tildebeta, \tildebeta) = \mu .
\end{equation*} 
Thus, if $ V_{(\lambda,\lambda)} \boxtimes V_{\mu}^{*} \boxtimes V_{\mu}$ contains a relative invariant $f$, 
we have $ (\tildebeta, \tildebeta) = \mu \in \Lambda^+_{2n} $ and
$ \alpha \varpi_{n} + \tildebeta = \lambda \in \Lambda^+_{n}$, which completes the proof.
\end{proof}

Define polynomials on $V_{\C} =  \Alt_{2n}(\C) \times \Mat_{2n}(\C)$ by
\begin{equation}\label{eq:basic.relative.invariants.sym-CaseH}
D(Z, Y) = \pf Z, \quad 
E(Z, Y) = \det Y, \quad 
P_k(Z, Y) = \pf_k(\transpose{Y} Z Y) \:\: (1 \leq k \leq n), 
\end{equation}
where $ \pf_k(\transpose{Y} Z Y) $ is the principal $ 2 k $-th pfaffian of $ \transpose{Y} Z Y \in \Alt_{2 n}(\C) $. 

\begin{corollary}\label{Cor:BasicH}
The basic relative invariants of 
$(\HB_{\C}, V_{\C})$ in \eqref{eq:Prehom-H-Complexification} are
given by $ D, \; E, \; P_k (1 \leq k \leq n -1) $ given in \eqref{eq:basic.relative.invariants.sym-CaseH}.
%The basic relative invariants of the complex prehomogeneous space $(\HB_{\C}, V_{\C})$ in \S \ref{subSec:C-fyRealPreHom} are
%given by \eqref{eq:basic.relative.invariants.sym-CaseH}.
\end{corollary}

\begin{proof}
If $ {\det}^{\alpha} \boxtimes \Delta^{\beta} $ is the character corresponding to a non-zero relative invariant $f \in \C[\Alt_{2n}(\C) \times \Mat_{2n}(\C)]$, 
we have \eqref{condition-of-characters.in.VC.CaseH} by Lemma \ref{Lem:relinv-CaseH}.
Then, it follows that there exist nonnegative integers $ p, q, (\ell_1, \dots, \ell_{n - 1}) $ satisfying
\begin{equation*}%\label{eq:linear.decomp.of.character:CaseC-Unn}
(\alpha, \tildebeta) 
= p (1, 0) + q (-1, \varpi_n) + \sum_{k = 1}^{n - 1} \ell_k (0, \varpi_k) .
\end{equation*}
Note that characters in the sum correspond to relative invariants given in  \eqref{eq:basic.relative.invariants.sym-CaseH}, which completes the proof.
\end{proof}

\subsubsection{Real relative invariants}\label{subsec:pfaffians.quaternionic.determinant}

Recall that the embedding $V \hookrightarrow V_{\C}$ is given by
\begin{equation*}
	V = \Her_{n}(\bbH) \times \Mat_{n}(\bbH) \to V_{\C} = \Alt_{2n}(\C) \times \Mat_{2n}(\C), \qquad 
	(z,y) \mapsto (J\zeta(z), \zeta(y)),
\end{equation*}
where $J$ and $\zeta \colon \Mat_{n}(\bbH) \hookrightarrow \Mat_{2n}(\C)$ are given in \eqref{eq:defGFandJ} and \eqref{eq:def-zeta}, respectively.
Thus, the restrictions to $V$ of relative invariants in \eqref{eq:basic.relative.invariants.sym-CaseH} are given by
\begin{equation}\label{eq:DEP-caseH-temporaly}
D = \pf (J\zeta(z)), \quad 
E = \det \zeta(y), \quad 
P_k = \pf_k(\transpose{\zeta(y)} J\zeta(z) \zeta(y)) \:\: (1 \leq k \leq n - 1).
\end{equation}
In order to describe these invariants directly in terms of $\Her_{n}(\bbH)$ and $\Mat_{n}(\bbH)$ without using the embedding $\zeta \colon \Mat_{n}(\bbH) \hookrightarrow \Mat_{2n}(\C)$,
we recall the Dieudonn\'e and Moore determinants of quaternionic matrices (see \cite{Aslaksen.1996} for a general exposition).

We normalize the Dieudonn\'e determinant by
$\Ddet(x) = \sqrt{\det \zeta(x)} \geq 0 $ (note that $ \det \zeta(x) \geq 0 $).  
For $ z \in \Her_n(\bbH) $, let $ r_1, \dots, r_n \in \R $ be the eigenvalues of $ z $ counted with multiplicity.
Then, the Moore determinant is defined as $ \Mdet(z) = r_1 r_2 \cdots r_n $ and it satisfies 
\begin{equation}\label{eq:def.Mdet.Ddet}
 \Mdet(z) = (-1)^{q} \Ddet(z) \;\; (\textrm{if } \sgn z=(p,q)),
 \qquad
 \det \zeta(z) = \Mdet(z)^2 = \Ddet(z)^2,
\end{equation}
where $\sgn z$ is the signature of $z \in \Her_{n}(\bbH)$, i.e., the number of positive and negative eigenvalues.
Note that by \cite[Thm.~9 and p.~64]{Aslaksen.1996}, we have
\begin{equation}\label{eq:Pf=Mdet-Ddet=detzeta}
	\pf(J \zeta (z)) = \Mdet (z), \quad \textrm{and} \quad
	\Ddet(x) = \sqrt{\det \zeta(x)} \geq 0,  
\end{equation}
which imply
\begin{equation*}
	D(z,y) = \pf (J\zeta(z)) = \Mdet (z), \quad \textrm{and} \quad 
	E(z,y) = \det \zeta (y) = \Ddet (y)^{2}.
\end{equation*}
Moreover, it follows from straightforward calculations that 
\begin{equation}\label{eq:YJZY=Jyzy}
	\transpose{\zeta(y)} J\zeta(z) \zeta(y) = J \zeta(y^{*}zy),
\end{equation}
and therefore we have
\begin{equation*}
	P_{k}(z,y) = \pf_k (J \zeta(y^{*}zy)) = \Mdet \big( (y^{*}zy)_{[k],[k]} \big),
\end{equation*}
where $(y^{*}zy)_{[k],[k],}$ denotes the leading
$k\times k$ principal submatrix of $y^{*}zy$.
Thus, the relative invariants on $V = \Her_{n}(\bbH) \times \Mat_{n}(\bbH)$ in \eqref{eq:DEP-caseH-temporaly} are equal to
\begin{equation}\label{eq:quaternionic-real-basic-relative-invariants.CaseH}
 D =\Mdet(z), \quad 
 E =\Ddet(y)^2, \quad 
 P_k = \Mdet((y^* z y)_{[k], [k]})
 \:\:(1\leq k \leq n - 1).
\end{equation}
%
%Also we write $ P_n(z, y) = \Mdet(y^* z y) = E(z, y) D(z, y) $ for convenience. 

\subsection{Summary of complexification of the real prehomogeneous vector space}\label{subSec:C-fyRealPreHom}
By \eqref{eq:Cfied-pv-action.sym.CaseR-Unn}, \eqref{eq:action.of.Cfied.PV.CaseC-Unn},
and \eqref{eq:Prehom-H-Complexification},
we can take the following complexifications of the real prehomogeneous vector spaces given in \eqref{eq:def-PreHomHBV}:
{\small
\begin{equation*}
\begin{array}{|c|c|c|c|}
\hline
	\F \smallvstrut & \HB_{\C}   & V_{\C} & \textrm{action} \\ \hline 
	\R \smallvstrut & \GL_n(\C) {\times} B_n(\C) & \Sym_n(\C) {\times} \Mat_n(\C) & (g, b) (z, y) = (\transpose{g}^{-1} z g^{-1}, g y b^{-1}) \\ \hline 
	\C \smallvstrut & \GL_n(\C)^{2} {\times} (B_{n}^{+} {\times} B_{n}^{-}) & \Mat_n(\C)^{3}& (g,h,b,c) (W,Z,Y) = (c W h^{-1},  h Z g^{-1}, g Y b^{-1}) \\ \hline 
	\bbH \smallvstrut & \GL_{2n}(\C) {\times} P_{(2^{n})} & \Alt_{2n}(\C) {\times} \Mat_{2n}(\C)& (g, b) (Z, Y) =(\transpose{g}^{-1} Z g^{-1}, g Y b^{-1}) \\ \hline
\end{array}
\end{equation*}
}

\subsection{Summary of real relative invariants}\label{subSec:RelInvR}
In this subsection, we summarize the real relative invariants on the real prehomogeneous vector space \eqref{eq:def-PreHomHBV}.
\begin{convention}\label{Conv:H.det} 
In this article, we set
\begin{equation*}
	\det z \coloneqq \Mdet z, \qquad \Delta_k( z ) \coloneqq \Mdet(z_{[k], [k]}) \qquad \textrm{ for }z \in \Her_{n}(\bbH),
\end{equation*}
where $\Mdet$ is the Moore determinant given in \eqref{eq:def.Mdet.Ddet}, and
$z_{[k],[k],}$ denotes the leading $k\times k$ principal submatrix of $z$ .
Note that \eqref{eq:def.Mdet.Ddet} implies
\begin{equation*}
	|\Mdet(z)| = |\Ddet(z)|.
\end{equation*}
\end{convention}

By \eqref{eq:real.basic.relative.invariants.Her-CaseR}, \eqref{eq:real.basic.relative.invariants.Her-CaseC},
and \eqref{eq:quaternionic-real-basic-relative-invariants.CaseH} (and Convention \ref{Conv:H.det}),
we define real relative invariants $D,E$ and $P_{k}$ on $V =\Her_{n}(\F) \times \Mat_{n}(\F)$ by the following table:
\begin{equation}\label{table:RealRelInv}
\begin{array}{|c|c|c|c|c|}
\hline
	\F \smallvstrut & D(z,y)  & E(z,y) & P_{k}(z,y)\:\:(1\leq k \leq n-1) & P_{n}(z,y)\\ \hline 
	\R \smallvstrut & \det z & \det y & \Delta_k(\transpose{y} z y) & (\det z)|\det y|^{2} =DE^{2} \\ \hline 
	\C \smallvstrut & \det z & |\det y|^2 & \Delta_k(y^* z y) & (\det z)|\det y|^{2} =DE \\ \hline 
	\bbH \smallvstrut & \det z &   |\det y|^2 & \Delta_{k}(y^* z y) & (\det z)|\det y|^{2} =DE  \\ \hline
\end{array}
\end{equation}
%\begin{equation}\label{table:RealRelInv}
%\begin{array}{|c|c|c|c|c|}
%\hline
%	\F \smallvstrut & D(z,y)  & E(z,y) & P_{k}(z,y)\:(1\leq k \leq n-1) & P_{n}(z,y) \\ \hline 
%	\R \smallvstrut & \det z & \det y & \Delta_k(\transpose{y} z y) & \Delta_{n}(\transpose{y} z y) = DE^{2}  \\ \hline 
%	\C \smallvstrut & \det z & |\det y|^2 & \Delta_k(y^* z y) & \Delta_n(y^* z y) = DE \\ \hline 
%	\bbH & \det z \coloneqq \Mdet z &   \Ddet(y)^2 & \Delta_k(\transpose{y} z y) \coloneqq \Mdet((y^* z y)_{[k], [k]}) & \Mdet(y^* z y) = DE \\ \hline
%\end{array}
%\end{equation}
%Recall that the action of $\HB = \GL_{n}(\F) \times B_{n}(\F)$ on $V$ is given by
%\begin{equation*}%\label{eq:formualActionInverse}
%	(a,b)^{-1} \cdot (z,y) = (a^{*} z a, a^{-1}yb).
%\end{equation*}
%The value at $(a,b) \in \GL_{n}(\F) \times B_{n}(\F)$ of 
The corresponding characters (in Conventions \eqref{eq:def-relative-invariant} and \ref{Conv:H.det}) of \eqref{table:RealRelInv} are the following:
\begin{equation}\label{table:RealRelInv-Characters}
\begin{array}{|c|c|c|c|c|}
\hline
	\F \smallvstrut & \chi_{D}(a,b)  & \chi_{E}(a,b) & \chi_{P_{k}}(a,b) \:\: (1\leq k \leq n-1)  \\ \hline 
	\R \smallvstrut & |\det a|^{2} & (\det a)^{-1}\det b & |\Delta_k(b)|^{2} \\ \hline 
	\C \smallvstrut & |\det a|^{2} & |\det a|^{-2}|\det b|^{2} & |\Delta_k(b)|^{2} \\ \hline 
	\bbH \smallvstrut & %|\det a|^{2} \coloneqq 
	|\det a|^{2} & |\det a|^{-2} |\det b|^{2} & 
%	|\Delta_k(b)|^{2}\coloneqq 
|\Delta_{k}(b)|^{2} 
	 \\ \hline
\end{array}
\end{equation}
Note that we have
\begin{equation*}
\begin{split}
	\Mdet(a^{*} z a) & = \pf(J \zeta (a^{*} z a)) = \pf(\transpose{\zeta (a)} J \zeta (z) \zeta( a)) = \det (\zeta(a)) \pf (J\zeta(z))  \\
	& = \Ddet (a)^{2} \Mdet (z)
\end{split}
\end{equation*}
by \eqref{eq:Pf=Mdet-Ddet=detzeta} and \eqref{eq:YJZY=Jyzy}, and the general property of the pfaffian.

%Using these relative invariants, we define the following kernel,
%which is used to the construction of the intertwining operators.
%
%
%
%
%\begin{definition}
%For $\alpha \in \C$ and $\beta \in \C^{n}$, we define a function on $V = \Her_{n}(\F) \times \Mat_{n}(\F)$ by
%\begin{equation}\label{eq:def-KernelK}
%	K^{\alpha,\beta}(z,y) \coloneqq |D(z,y)|^{\alpha} \prod_{k=1}^{n-1} |P_{k}(z,y)|^{\beta_{k}}.
%\end{equation}
%\end{definition}
%
%
%
%\begin{lemma}\label{Lem:covariance-of-Kernel}
%For $\alpha \in \C$ and $\beta \in \C^{n}$, the function $K^{\alpha,\beta}$ defined in \eqref{eq:def-KernelK} satisfies
%\begin{equation*}
%	K((a,b)^{-1} \cdot (z,y) ) =\Big(  |\det a |^{2\alpha} \eta_{\beta}(b)| \Big) K( z,y ),
%\end{equation*}
%where we set 
%$\eta_{\beta} (b) = |\Delta(b)|^{\beta} =|\Delta_{1}(b)|^{\beta_1} \cdots |\Delta_{n}(b)|^{\beta_n}$.
%\end{lemma}
%
%\begin{proof}
%This follows from \eqref{table:RealRelInv-Characters}, and the definition \eqref{eq:def-KernelK} of $K^{\alpha,\beta}$.
%\end{proof}

\section{Integral kernels}\label{sec:operators}
In this section, we define a kernel on $V = \Her_{n}(\F) \times \Mat_{n}(\F)$, which is used for the construction of the intertwining operators between (degenerate) principal series representations.

\subsection{Open orbits on the real prehomogeneous vector space}\label{subsec:decomposition.real.open.orbits}
First, we describe the open $ \HB $-orbits in $ V = \Her_{n}(\F) \times \Mat_{n}(\F) $.
We define an open subset of $V$ by
\begin{equation}\label{eq:Ucal-definition}
 \calU =  
 \{ (z, y) \in \Her_{n}(\F) \times \Mat_{n}(\F)
 \mid P_{k}(z,y) \neq 0 \:\: (1\leq k\leq n) \} \quad \subset \quad V.
\end{equation} 
where $P_{k}$ is given in \eqref{table:RealRelInv}.
Note that $\calU$ is $\HB$-stable because $P_{k}$ is a relative invariant.
\begin{lemma}\label{lem:hermitian-triangular-elimination}
Let $ (z, \unitmatrix_{n}) \in \calU $.  
Then there exist $b\in B_n(\F)$ such that
\begin{equation}\label{eq:LDLstar-decomposition}
 z = b^* \diag(\varepsilon_{1},\dots,\varepsilon_{n}) b,
 \qquad
 \varepsilon_k P_{k-1}(z, \unitmatrix_{n}) =  P_k(z, \unitmatrix_{n})
\end{equation}
for some $\varepsilon = (\varepsilon_{1},\dots,\varepsilon_{n}) \in \{-1,1\}^{n}$,
where $P_{k}$ is given in \eqref{table:RealRelInv}, and we put $P_0(z, \unitmatrix_{n}) = 1$.
\end{lemma}

\begin{remark}
This also follows from the results of \cite{NT.2026} in the case $\F=\R$ or $\C$.
\end{remark}

\begin{proof}[Proof of Lemma \ref{lem:hermitian-triangular-elimination}.]
We argue by induction on $n$.  The case $n=1$ is immediate. Write
\[
 z=\begin{pmatrix}z_0&v\\v^*&s\end{pmatrix},
 \qquad z_0\in\Her_{n-1}(\F), \quad v \in \Mat_{n-1,1}(\F), \quad s \in \R.
\]
Note that the assumption $ (z, \unitmatrix_{n}) \in \calU $ implies that $k$-th principal minor of $z$ is nonzero because $P(z, \unitmatrix_{n}) = \Delta_{k}(z)$. 
Thus, $z_{0}$ is invertible, and we have
\begin{equation}\label{eq:Schur-complement-factorization}
 z=
 \begin{pmatrix}\unitmatrix_{n-1}&z_0^{-1}v\\0& \sqrt{|s-v^*z_0^{-1}v|}\end{pmatrix}^{\!*}
 \begin{pmatrix}z_0&0\\0& \sgn(s-v^*z_0^{-1}v)\end{pmatrix}
 \begin{pmatrix}\unitmatrix_{n-1}&z_0^{-1}v\\0&\sqrt{|s-v^*z_0^{-1}v|}\end{pmatrix}.
\end{equation}
(Note that $s-v^*z_0^{-1}v \in \mathbb{R} \backslash \{0\}$, since $ z_0^{-1} \in \Her_{n-1}(\bbF)$ and $ z $ is non-singular.)
Applying the induction hypotheses to
$z_0 \in \Her_{n-1}(\F)$, we have the lemma.
\end{proof}

For $\varepsilon = (\varepsilon_{1},\dots,\varepsilon_{n}) \in \{1,-1\}^{n}$ and $P_{k}$ in \eqref{table:RealRelInv}, we define
\begin{equation}\label{eq:real-open-orbit-epsilon}
 \calO_\varepsilon =
 \left\{(z,y)\in\calU  \Bigm| 
 \varepsilon_k  \sgn(P_{k-1}(z,y)) 
 =\sgn(P_{k}(z,y))\:\: \text{ for }1\leq k\leq n\right\},
\end{equation}
where we set $P_{0}(z,y)=1$. It is clear that $ \calO_\varepsilon \cap \calO_{\varepsilon'} = \emptyset $ for any $ \varepsilon \neq \varepsilon' $ by definition.

\begin{lemma}\label{Lem:open-orbits-signature-fiber}
Consider the prehomogeneous vector space $(\HB,V)$ given in \eqref{eq:def-PreHomHBV}.
Then, $\{\calorbit_{\varepsilon} \mid \varepsilon \in \{-1,1\}^{n}\}$ given in \eqref{eq:real-open-orbit-epsilon} is the set of all open $\HB$-orbits in $V$,
and
each $\calO_\varepsilon $ has a representative 
$(\diag(\varepsilon_1,\ldots,\varepsilon_n),\unitmatrix_n) \in \Her_{n}(\F) \times \Mat_{n}(\F) = V$.  
\end{lemma}

\begin{proof}
Let $(z,y)\in\calU $. Then,  $y \in \GL_{n}(\F)$ because $P_{n}(z,y) = \det(z) \det(y)^{2} \neq 0$ by \eqref{table:RealRelInv} and \eqref{eq:Ucal-definition}.
Thus,
$(y^{-1},\unitmatrix_n) \in \GL_{n}(\F) \times B_{n}(\F) = \HB $ and we have
\begin{equation*}
	(y^{-1},\unitmatrix_n) \cdot (z,y) = (y^{*}zy,\unitmatrix_n).
\end{equation*}
Moreover, Lemma~\ref{lem:hermitian-triangular-elimination} implies that there exist $b \in B_{n}(\F)$ and $\varepsilon \in \{-1,1\}^{n}$ such that we have
\begin{equation*}
	(b^{-1}, b ) \cdot (y^{*}zy,\unitmatrix_n ) = (\diag(\varepsilon_1,\ldots,\varepsilon_n),\unitmatrix_n),
\end{equation*}
which completes the proof.
\end{proof}

\subsection{Kernel of intertwiner}\label{subsec:kernel.and.covariance}

%The following kernel is what we want to construct the intertwiner.

\begin{definition}\label{Def:KernelK-signature}
For $ \alpha \in \C , \beta \in \C^n $,
we define a function on $K^{\alpha,\beta}$ on  $\Her_{n}(\bbF) \times \Mat_{n}(\bbF)$ by
\begin{equation*}
 K^{\alpha,\beta}(z,y)
 =|D(z,y)|^{\frac{\alpha}{2}}\prod_{k=1}^n |P_k(z,y)|^{\frac{\beta_k}{2}},
\end{equation*}
where $D$ and $P_{k}$ are given in \eqref{table:RealRelInv}.
Then, for $\varepsilon \in \{-1,1\}^{n}$, we also define $K_{\varepsilon}^{\alpha,\beta}$ by
\begin{equation}\label{eq:def-kernel-signature}
 K_{\varepsilon}^{\alpha,\beta}(z,y)
 =\charfun_{\calorbit_{\varepsilon}}(z,y)K^{\alpha,\beta}(z,y),
\end{equation}
where 
$\charfun_{\calorbit_{\varepsilon}}(z,y)$ is the characteristic function of $\calorbit_{\varepsilon} \subset \Her_{n}(\bbF) \times \Mat_{n}(\bbF) = V$ given in \eqref{eq:real-open-orbit-epsilon}.
\end{definition}

\begin{lemma}\label{Lem:covarianceKernelSign}
For $(a,b) \in \GL_n(\F) \times B_{n}(\bbF) = \HB$, we have
\begin{equation}\label{eq:kernelsignature-covariance}
 K_{\varepsilon}^{\alpha,\beta}
 \bigl((a,b)^{-1}\cdot (z,y) \bigr)
 = \Big(  |\det a |^{\alpha} |\Delta(b)|^{\beta} \Big)
 K_{\varepsilon}^{\alpha,\beta}(z,y).
\end{equation}
\end{lemma}

\begin{proof}
This follows from \eqref{table:RealRelInv-Characters} and the fact that $\calorbit_{\varepsilon}$ is an $\HB$-orbit (Lemma \ref{Lem:open-orbits-signature-fiber}).
\end{proof}

\section{Absolute convergence and continuity of the integral intertwiner}\label{sec:abs.convergence.intertwiner}
In this section, we prove Theorem \ref{Thm:IntroIntertwinerSmooth}.
In the following, 
we always extend a character $\chi$ of $\GL_{n}(\F)$ to that of $P = H \ltimes U$ by $\chi(h(a)u) = \chi(a)$, where $h\colon \GL_{n}(\F) \xrightarrow{\sim} H$ is given in \eqref{eq:common-levi-embedding}.

\subsection{Continuous induced representations}
In this subsection, we fix some notations of the continuous parabolic inductions, and provide its elementary properties.

\subsubsection{Unnormalized continuous parabolic induction}
For $\alpha \in \C$ and $\beta \in \C^{n}$, 
we define characters of $ P $ and $ B_H $ by 
\begin{align*}
\chi_{\alpha}(a) &= |\det a|^{\alpha}\quad ( a \in \GL_{n}(\bbF)), 
\intertext{and}
\eta_{\beta}(b) &= |\Delta(b)|^{\beta} := |\Delta_{1}(b)|^{\beta_{1}} \cdots |\Delta_{n}(b)|^{\beta_{n}}\quad ( b \in B_{n}(\F) = B_{H}).  
\end{align*}
By our convention above, $ \chi_{\alpha} $ is extended to a character of $ P $.  
We denote the unnormalized continuous parabolic inductions by 
\begin{equation}\label{eq:defIndContG}
\begin{split}
 \IContG(\chi_{\alpha})
&= \{ f \in C(G) \mid f(g p) = \chi_{\alpha}(p)^{-1} f(g)\quad \textrm{for } g \in G \textrm{ and } p \in P \} ,
 \\
 \IContH(\eta_{\beta})
&= \{ f \in C(H) \mid f(h b)= \eta_{\beta}(b)^{-1} f(h) \quad \textrm{for } h \in H \textrm{ and } b \in B_{H} \} , 
\end{split}
\end{equation}
where the actions are given by the left translations:
\begin{equation*}
 \pi(g)f(x) = (gf)(x) =  f(g^{-1} x) 
\end{equation*}
in both cases.  The notation $ (gf)(x) $ is an abbreviation of $ \pi(g) f(x) $, and 
if we need to be more precise, we will write $ \pi_P^G(g) f $ or $ \pi_{B_H}^H(h) $ respectively.  
For $f \in \IContG(\chi_{\alpha})$, by abuse of notation, we sometimes write 
\begin{equation}\label{eq:fnz}
 f(z) \coloneqq f(n^-(z)),
\end{equation}
where $n^{-} \colon \Her_{n}(\F) \xrightarrow{\sim} U^{-}P \subset G/P $ is given in \eqref{eq:common-open-cell}.

\begin{lemma}\label{lem:noncompact-picture-action.on.Hern}
For $a\in\GL_n(\F) \simeq H$, $f \in \IContG(\chi_{\alpha})$ and $z\in\Her_n(\F) \simeq U^{-}$, we have
\begin{equation}\label{eq:noncompact-action}
(af)(z) =|\det a|^{\alpha} f(a^* z a).
\end{equation}
\end{lemma}

\begin{proof}
By \eqref{eq:common-levi-embedding} and \eqref{eq:common-open-cell}, we have
\begin{equation*}
	h(a)^{-1} n^-(z) h(a) = n^-(a^* z a). 
\end{equation*}
Then, by the definition \eqref{eq:defIndContG}, we obtain
\begin{align*}
(af)(z) = \pi(h(a)) f(z)
=f\bigl(h(a)^{-1} n^-(z)\bigr)
=f\bigl(n^-(a^* z a) h(a)^{-1}\bigr)
=|\det a|^{\alpha} f(a^* z a),
\end{align*}
which completes the proof.
\end{proof}

\begin{lemma}\label{Lem:InvMeasure}
The $ H $-invariant measure on $\Her_{n}(\F)$ is (up to scalar) given by
\begin{equation}\label{eq:common-invariant-measure}
 d\omega(z)
 =|\det(z)|^{-\kappa}\,dz, \qquad 
\text{ where } \quad 
\kappa = \wfrac{n - 1}{2} \dim_\R \F + 1 , 
\end{equation}
($\kappa$ is explicitly given in \eqref{eq:intro-settings}) 
and $dz$ is the Lebesgue measure on $\Her_{n}(\F) \simeq \R^{n \kappa} $.  
\end{lemma}

\begin{proof}
This follows from straightforward calculations of the Jacobian.
\end{proof}

\subsubsection{$L^{2}$ norm}\label{subsec:compact.picture}

Let $K = \{g \in G \mid g^{*}g =1\}$ be a maximal compact subgroup of $ G $,
and put $M=K\cap P$, which is a maximal compact subgroup of $ H $. 
Then we have an isomorphism $K/M\simeq G/P$.
\begin{equation*}%\label{eq:G.K.M}
\begin{array}{ccccccccc}
%K_{H}
&&&&&& K & \subset & G  \\
%\rotatebox{90}{$\eqqcolon$}
&&&&&&\rotatebox{90}{$\subset$} & & \rotatebox{90}{$\subset$} \\
K_{H} & \coloneqq & K \cap H &=& K\cap P&=&M  & \subset & P.
\end{array}
%\qquad
%\begin{array}{|c|c|c|c|}
%\hline
%\F&\R&\C&\bbH\\\hline
%K&\U(n)&\U(n)\times\U(n)&\U(2n)\\ \hline
%M&\OO(n)&\U(n)&\USp(2n)\\ \hline
%\end{array}
\end{equation*}
Define the $ L^2 $ norms on $\IContG(\chi_{\alpha}) \simeq C(K/M)$ and $\IContH(\eta_{\beta}) \simeq C(K_{H}/K_{H} \cap B_{H})$ by
\begin{equation}\label{eq:DefL2Norm}
 \|f\|_{G,\alpha}^2=\int_{K/M}|f(k)|^2\,d\bar k, \qquad 
 \|f\|_{H,\beta}^2=\int_{K_{H}/K_{H} \cap B_{H}}|f(k)|^2\,d\bar k,
\end{equation}
respectively. Note that for $ f \in \IContG(\chi_{\alpha}) \simeq C(K/M)$, we have an obvious inequality 
\begin{equation}\label{eq:L2<=sup}
	\|f\|_{G,\alpha}=\Big(\int_{K/M}|f(k)|^2\,d\bar k\Big)^{1/2}
	\leq \sup_{k \in K}f(k) \eqqcolon \|f\|_{K,\infty} ,
\end{equation}
where $ \vol(K/M) $ is normalized to $ 1 $.

\begin{lemma}\label{lem:revised-compact-factorization}
For $z\in\Her_n(\F)$, set
$s=(1+z^2)^{1/2}$ and $w=z(1+z^2)^{-1} = zs^{-2}$. Then
\begin{equation}\label{eq:defn-khn+}
 n^-(z)=k(z)h(s)n^+(w),\quad \textrm{where }\:
 k(z) \coloneqq \begin{pmatrix}s^{-1}&-zs^{-1}\\zs^{-1}&s^{-1}\end{pmatrix}\in K,
 \:\: n^+(w) \coloneqq \begin{pmatrix}1 &w\\0&1\end{pmatrix}.
\end{equation}
Consequently, for $\alpha \in \C$ and $f\in \IContG(\chi_{\alpha})$, we have 
\begin{equation}\label{eq:revised-compact-section}
 f(z)=|\det(1+z^{2}) |^{-\alpha/2} f(k(z)).
\end{equation}
\end{lemma}

\begin{proof}
Note that all $s,z,w \in \Her_{n}(\bbF)$ commute by definition.
Then, \eqref{eq:common-levi-embedding} and \eqref{eq:common-open-cell} imply
\begin{equation*}
	k(z)h(s)n^{+}(w) = 
	\begin{pmatrix}s^{-1}&-zs^{-1}\\zs^{-1}&s^{-1}\end{pmatrix}
	\begin{pmatrix}s&0\\0&(s^{*})^{-1}\end{pmatrix}
	\begin{pmatrix}1&w\\0&1\end{pmatrix} =
	\begin{pmatrix}1&0\\z&1\end{pmatrix} = n^{-}(z).
\end{equation*}
Recall the matrix $J $ given in \eqref{eq:defGFandJ}. Then, we have
\begin{equation*}
	k(z)^{*} k(z) = \begin{pmatrix}s^{-1}&-zs^{-1}\\zs^{-1}&s^{-1}\end{pmatrix}\begin{pmatrix}s^{-1}&zs^{-1}\\-zs^{-1}&s^{-1}\end{pmatrix} = 1
\end{equation*}
and 
\begin{equation*}
	k(z)^{*} J k(z) = \begin{pmatrix}s^{-1}&-zs^{-1}\\zs^{-1}&s^{-1}\end{pmatrix} \begin{pmatrix}
        0 & 1 \\ - 1 & 0
    \end{pmatrix} \begin{pmatrix}s^{-1}&zs^{-1}\\-zs^{-1}&s^{-1}\end{pmatrix} = J,
\end{equation*}
which show $k(z) \in K =\{ g \in G \mid g^{*}g =1\}$. 
Thus, 
the definition \eqref{eq:defIndContG} of $\IContG(\chi_{\alpha})$ imply
\begin{equation*}
	f(z) = f( n^{-}(z) ) = f( k(z)h(s)n^+(w) ) = |\det s |^{-\alpha} f(k(z))  = |\det(1+z^{2})^{1/2} |^{-\alpha} f(k(z)),
\end{equation*}
which completes the proof.
\end{proof}

\begin{lemma}\label{Lem-norm-formula-2024-11-06}
There exists a constant $c>0$ such that
the $L^{2}$ norm of \eqref{eq:DefL2Norm} is given by 
\begin{equation}\label{eq:L2Norm}
 \|f\|_{G,\alpha}^2
 =c\int_{\Her_n(\F)} |f(z)|^2 |\det(1+z^{2})|^{\Re \alpha - \kappa}\,dz \qquad  \textrm{ for }f \in \IContG(\chi_{\alpha}),
\end{equation}
where $dz$ is the Lebesgue measure on $\Her_{n}(\bbF)$,  and $\kappa$ is given in \eqref{eq:common-invariant-measure}.
\end{lemma}

\begin{proof}
By \eqref{eq:revised-compact-section}, we have
\begin{equation*} 
\begin{split}
	|f(z)|^2 |\det(1+z^{2})|^{\Re \alpha - \kappa}& = 
	|f(k(z))|^2 |\det(1+z^{2})|^{-\Re \alpha} |\det(1+z^{2})|^{\Re \alpha - \kappa}\\
	&=|f(k(z))|^2 |\det(1+z^{2})|^{- \kappa}.
\end{split}
\end{equation*}
Moreover,
there exists $c>0$ (which depends on the normalizations of the measures) satisfying
\begin{equation*}
	c\int_{\Her_n(\F)} |f(k(z))|^2 |\det(1+z^{2})|^{- \kappa}\,dz
	= \int_{K/M}|f(k)|^2\,d\bar k =  \|f\|_{G,\alpha}^2
\end{equation*}
by \cite[Proposition~8.46]{Knapp.2002}, which completes the proof.
\end{proof}

\subsection{A uniform estimate for the integral}
In this subsection, we prove Theorem \ref{theorem-condition-convergence-of-Tf} given below,
which establish a uniform estimate of the integral with the kernel $K_{\varepsilon}^{\alpha,\beta}$ in \eqref{eq:def-kernel-signature}.
Let us prepare a lemma.

\begin{lemma}\label{Lem:partial-GS}
For $y \in \GL_{n}(\F)$, 
there exists a unique $ (u,b) \in \Mat_{n,k}(\F) \times B_{k}(\F)$ with $u^*u=\unitmatrix_k$ and $b_{jj} \in \R_{>0}$ for $1 \leq j \leq k$ such that we have $y_{[k]}= u b$,
where $y_{[k]} \in \Mat_{n,k}(\F)$ is the first $k$ columns of $y$,
and $b_{jj}$ is the $(j,j)$-th entry of $b \in B_k(\F) $.
\end{lemma}

\begin{proof}
Since the column vectors of $y_{[k]}$ form a basis of $\F^{k}$ because $y \in \GL_{n}(\F)$,
we can apply the Gram--Schmidt orthonormalization,
which completes the proof.
\end{proof}

To prove Theorem \ref{theorem-condition-convergence-of-Tf}, 
we need three estimates, which we prove in the series of lemmas below.

\begin{lemma}\label{Lem:app-compression-estimate}
Let $1\leq k\leq n$, $z\in\Her_n(\F)$, and 
$u\in\Mat_{n,k}(\F)$ with $u^*u=\unitmatrix_k$. 
Then, we have the following estimate 
\begin{equation*}%\label{eq:app-compression-estimate}
 \bigl|\Delta_k(u^*zu)\bigr|
 \leq \max_{i_1<\cdots<i_k}|\lambda_{i_1}\cdots\lambda_{i_k}|,
\end{equation*}
where $\lambda_{1},\dots,\lambda_{n}$ are eigenvalues of $z \in \Her_{n}(\bbF)$.
\end{lemma}

\begin{proof}
First, suppose $\F=\R$ or $\C$. 
Define the inner product on $\bigwedge^k\F^n$  by 
\begin{equation*}
 \left\langle v_1\wedge\cdots\wedge v_k,
 w_1\wedge\cdots\wedge w_k\right\rangle
 =\det\bigl( v_{i}^{*}w_j \bigr)_{1\leq i,j\leq k}.
\end{equation*}
Write $u=(u_1,\ldots,u_k)$ and set
$\xi=u_1\wedge\cdots\wedge u_k$. Since $u^{*} u = \unitmatrix_{k}$, we have
$
 \|\xi\|^2=\det(u^*u)=1.
$
Extending $z \in \Her_{n}(\bbF) \subset \End(\F^{n})$ to $ z\in \End(\bigwedge^{k} \F^{n})$ in the usual way, we have
\begin{align*}
 \det(u^*zu)
 =\det\bigl( u_{i}^{*} zu_j \bigr)_{1\leq i,j\leq k}\notag
 =\left\langle u_1\wedge\cdots\wedge u_k,
 zu_1\wedge\cdots\wedge zu_k\right\rangle
 =\langle\xi,z \cdot \xi\rangle.
\end{align*}
Thus, by the definition of the operator norm, we get
\begin{equation*}
 |\det(u^*zu)|
 \leq\|\xi\|\,\|z \cdot \xi\|
 \leq\|z\|_{\mathrm{op}, \:\bigwedge^{k}\bbF^{n}} \norm{\xi}^2
 = \max_{i_1<\cdots<i_k}|\lambda_{i_1}\cdots\lambda_{i_k}|,
\end{equation*}
in Cases {\caseR} and {\caseC}.
Case {\caseH} easily follows from Case {\caseC} by using the embedding $\zeta \colon \Mat_{n}(\bbH) \hookrightarrow \Mat_{2n}(\C)$ of \eqref{eq:def-zeta}.
\end{proof}

\begin{lemma}\label{lem:revised-minor-bound}
For a compact subset $C\subset H$ and $1\leq k\leq n$, there exists a constant 
$A_{C,k} > 0$ such that
\begin{equation*}%\label{eq:revised-minor-bound}
 |P_k(z,y)|\leq A_{C,k}|\det(1+z^{2})|^{1/2} \qquad \textrm{for any } \;\; y\in C,
\end{equation*}
where $P_{k}$ is given in \eqref{table:RealRelInv}.
\end{lemma}

\begin{proof}
Let $y \in H= \GL_{n}(\F)$, and take $ (u,b) \in \Mat_{n,k}(\F) \times B_{k}(\F)$ given in Lemma \ref{Lem:partial-GS}.
Write $\lambda_1,\ldots,\lambda_n$ for the eigenvalues of $z \in \Her_{n}(\F)$, then
Lemma \ref{Lem:app-compression-estimate} and \eqref{table:RealRelInv} imply that we have
\begin{equation*}
 |P_k(z,y)| = |\Delta_{k}(y^{*}zy)| = |\Delta_{k}(b^{*}u^{*}zub)| = |\Delta_{k}(b)|^{2} |\Delta_{k}(u^{*}zu)| \leq 
 |\Delta_{k}(b)|^{2} \max_{i_{1} < \dots <i_{k} } |\lambda_{i_{1}} \cdots \lambda_{i_{k}}|.
\end{equation*}
Because $C$ is compact, there is $A_{C,k} >0$ satisfying $|\Delta_{k}(b)|^{2} \leq A_{C,k}$ for any $y \in C$, and thus
\begin{equation*}
	 |P_k(z,y)| \leq A_{C,k} 
	\max_{i_{1} < \dots <i_{k} } |\lambda_{i_{1}} \cdots \lambda_{i_{k}}|
	\leq A_{C,k} \prod_{i=1}^n(1+|\lambda_{i}|^2)^{1/2} = A_{C,k}|\det(1+z^{2})|^{1/2}.
\end{equation*}
This completes the proof.
\end{proof}

\begin{lemma}\label{Lem:integral-finite}
If $r+ 2s < 1 - 2\kappa $, where $\kappa$ is given in \eqref{eq:common-invariant-measure}, then we have
\begin{equation}\label{eq:revised-spectral-integrability}
 \int_{\Her_n(\F)} |\det z|^{r} |\det(1+z^{2})|^{s}\,dz<\infty.
\end{equation}
\end{lemma}

\begin{proof}
Note that the integrand of \eqref{eq:revised-spectral-integrability} is $\U_{n}(\bbF)$-invariant.  
Let us denote $ d = \dim_\R \F $.  Then, by \cite[Thm.~VI.2.3]{Faraut.Koranyi.1994}, we have 
\begin{equation*}
 \int_{\Her_n(\F)} |\det z|^{r} |\det(1+z^{2})|^{s}\,dz =c\int_{\R^n}
 \prod_{k=1}^{n} |\lambda_{k}|^{r} (1+\lambda_{k}^{2})^{s} 
 \prod_{i<j}|\lambda_i-\lambda_j|^d\,d\lambda
\end{equation*}
for some constant $c>0$, 
where $\lambda_{1},\dots,\lambda_{n} \in \R$ are interpreted as the eigenvalues of $z \in \Her_{n}(\F)$.  
An obvious inequality $(a-b)^{2} \leq 2(1+a^{2})(1+b^{2})$ for $a,b\in \R$ implies
\[
 \prod_{i<j}|\lambda_i-\lambda_j|^d \leq
 \prod_{i<j}2|1+\lambda_{i}^{2}|^{d/2}|1+\lambda_{j}^{2}|^{d/2} = c'\prod_{k=1}^{n}|1+\lambda_{k}^{2}|^{d(n-1)/2}
 =
 c'\prod_{k=1}^{n}(1+\lambda_{k}^{2})^{\kappa-1}
\]
where $ c' \coloneqq 2^{n(n-1)/2} $, and $\kappa = \tfrac{1}{2} {(n -1) d} + 1 $.
Thus, we have
\begin{align*}
\int_{\Her_n(\F)} |\det z|^{r} |\det(1+z^{2})|^{s}\,dz 
 &\leq  c c' \int_{\R^n}
 \prod_{k=1}^{n}|\lambda_{k}|^{r}  (1+\lambda_{k}^{2})^{s} 
 \prod_{k=1}^{n}(1+\lambda_{k}^{2})^{\kappa-1} d\lambda 
\\
 &= c c' \Big(   \int_{\R} |t|^{r}(1+t^{2})^{s + \kappa -1} dt \Big)^{n} ,
\end{align*}
which is finite if $ r + 2(s + \kappa -1) < -1 $.
This completes the proof.
\end{proof}

Finally, let us prove the main result of this section.

\begin{theorem}\label{theorem-condition-convergence-of-Tf}
Assume that 
\begin{equation}\label{eq:revised-convergence-region}
%\Re \alpha \geq 2\kappa, \qquad 
\Re \beta_k \geq 0 \:\: (1\leq k\leq n), \qquad
\Re \alpha - \sum_{k=1}^{n} \Re \beta_k  >2 \kappa - 1.
\end{equation}
For a compact subset $C \subset H$, there is a constant $A_C > 0 $ depending only on $C$ such that we have, for any $\varepsilon \in \{-1,1\}^{n}$, 
\begin{equation}\label{eq:revised-uniform-L2-bound}
     \sup_{y\in C}\int_{\Her_{n}(\F)} |f(z)K_{\varepsilon}^{\alpha,\beta}(z,y)|\,d\omega(z) \leq A_C\|f\|_{G,\alpha} <\infty
     \qquad\textrm{for any } f\in \IContG(\chi_{\alpha}),
\end{equation}
where $K_{\varepsilon}^{\alpha,\beta}$ is defined in \eqref{eq:def-kernel-signature} and 
$ \|f\|_{G,\alpha} $ is the $ L^2 $-norm (see \eqref{eq:DefL2Norm}).
\end{theorem}

\begin{proof}  
By the definitions \eqref{eq:def-kernel-signature} and \eqref{table:RealRelInv} of $K_{\varepsilon}^{\alpha,\beta}$ and $D$, respectively, we have
\begin{equation*}
	|K_{\varepsilon}^{\alpha,\beta}(z,y)|
	\leq |D(z,y)|^{\frac{\Re \alpha}{2}} \prod_{k=1}^{n} |P_k(z,y)|^{\frac{\Re \beta_k}{2}}
	= |\det(z)|^{\frac{\Re \alpha}{2}} \prod_{k=1}^{n} |P_k(z,y)|^{\frac{\Re \beta_k}{2}} .
\end{equation*}
Then, Lemma \ref{lem:revised-minor-bound} implies that there exists $A_{C} >0$ such that we have
\begin{equation}\label{eq:K<det(z)det(1+z)}
	|K_{\varepsilon}^{\alpha,\beta}(z,y)|^{2} |\det(z)|^{-2\kappa} 
	\leq |\det (z)|^{\Re \alpha - 2\kappa} A_{C}^{2} \prod_{k=1}^{n} |\det(1+z^{2})|^{\frac{\Re \beta_k}{2}}
\end{equation}
by the assumption $\Re \beta_{k} \geq 0$.
%Moreover, the assumption $\Re \alpha \geq 2\kappa$ implies that we have $|\det (z)|^{\Re \alpha - 2\kappa } \leq  |\det(1+z^{2})|^{\frac{\Re \alpha}{2} - \kappa } $, and therefore 
%%
%\begin{equation}\label{eq:detK<det(1+z)}
%\begin{split}
%	|\det(z)|^{-2\kappa}|K_{\varepsilon}^{\alpha,\beta}(z,y)|^{2}
%	& \leq |\det(1+z^{2})|^{\frac{\Re \alpha}{2} - \kappa } A_{C}^{2} \prod_{k=1}^{n} |\det(1+z^{2})|^{\frac{\Re \beta_k}{2}} \\
%	&=A_{C}^{2} |\det(1+z^{2})|^{\frac{\Re \alpha}{2} - \kappa + \sum \frac{\Re \beta_k}{2}}.
%\end{split}
%\end{equation}
%
On the other hand,
because $d\omega(z) = |\det(z)|^{-\kappa} dz $ by Lemma \ref{Lem:InvMeasure}, we have
\begin{align*}
 &|f(z)K_{\varepsilon}^{\alpha,\beta}(z,y)|\,d\omega(z)
  = |f(z)|\,|K_{\varepsilon}^{\alpha,\beta}(z,y)|\,|\det(z)|^{-\kappa}\,dz\\
 & \quad 
 = \bigl(|f(z)||\det(1+z^{2})|^{\frac{\Re \alpha-\kappa}{2}}\bigr) \bigl(|K_{\varepsilon}^{\alpha,\beta}(z,y)|\,|\det(z)|^{-\kappa} |\det(1+z^{2})|^{-\frac{\Re \alpha-\kappa}{2}}\bigr)\,dz.
\end{align*}
Thus, by the Cauchy--Schwarz inequality,  \eqref{eq:L2Norm} and \eqref{eq:K<det(z)det(1+z)}, we have
\begin{equation*}
\begin{split}
  & \left( \int_{\Her_{n}(\F)} |f(z)K^{\alpha,\beta}(z,y)|\,d\omega(z) \right)^2 \\
 & \quad 
 \leq \frac{A_{C}^{2}\|f\|_{G,\alpha}^2}{c}
 \left(\int_{\Her_{n}(\F)}
 |\det (z)|^{\Re \alpha - 2\kappa}  
 |\det (1+z^{2})|^{- \Re \alpha + \kappa  + \sum \frac{\Re \beta_k}{2} }\,dz\right).
\end{split}
\end{equation*}
Lemma \ref{Lem:integral-finite} implies that
the right-hand side is finite if 
$
(\Re \alpha - 2\kappa) +2(- \Re \alpha + \kappa  + \sum \frac{\Re \beta_k}{2} ) <1 - 2 \kappa
$,
which completes the proof.
\end{proof}

We call the region of $ \alpha \in \C, \beta \in \C^n $ given in \eqref{eq:revised-convergence-region} \emph{the region of convergence} in the following.

\subsection{Intertwining operators}
In this subsection, we prove that the integral with the kernel $K_{\varepsilon}^{\alpha,\beta}$ of \eqref{eq:def-kernel-signature} determines 
the $H$-intertwining operator between parabolic inductions
using Theorem \ref{theorem-condition-convergence-of-Tf}.
We start with the continuous induction.

\begin{theorem}
Let $\alpha \in \C$ and $\beta \in \C^{n}$ be in the region of convergence \eqref{eq:revised-convergence-region}.   
For any $\varepsilon \in \{-1,1\}^{n}$, the integral 
\begin{equation}\label{eq:def-Tsignature-Cor}
 (T_{\varepsilon}^{\alpha,\beta}f)(y) 
= \int_{\Her_{n}(\F)}
 f(z) K_{\varepsilon}^{\alpha,\beta}(z,y)
 d\omega(z) 
\end{equation}
defines a continuous $H$-intertwining operator
\begin{equation}\label{eq:def-TSign-Cont}
	T_{\varepsilon}^{\alpha,\beta} \colon \IContG(\chi_{\alpha})  \to \IContH(\eta_{-\beta}).
\end{equation}
Here $ d\omega(z) $ is the $ H $-invariant measure \eqref{eq:common-invariant-measure} on $ \Her_{n}(\F) $,
and $K_{\varepsilon}^{\alpha,\beta}$ is defined in \eqref{eq:def-kernel-signature},
and $\IContG(\chi_{\alpha}),\IContH(\eta_{-\beta})$ are given in \eqref{eq:defIndContG}.  
(Be alert on the minus sign in the character $ \eta_{-\beta} $.)
\end{theorem}

\begin{proof}
Theorem \ref{theorem-condition-convergence-of-Tf} implies that there exists $A_{K_{H}}$ such that we have
\begin{equation}\label{eq:NormTSign}
 \|T_{\varepsilon}^{\alpha,\beta}f\|_{K_{H},\infty}=\sup_{y\in K_{H}}|T_{\varepsilon}^{\alpha,\beta}f(y)| \leq A_{K_{H}}\|f\|_{G,\alpha} \leq A_{K_{H}}\|f\|_{K,\infty} <\infty
\end{equation}
by \eqref{eq:L2<=sup}, where $ f \in  \IContG(\chi_{\alpha})$.
Moreover, for $a \in H$, we have
\begin{equation*}
	(T_{\varepsilon}^{\alpha,\beta}f)(a^{-1}y) 
	= \int_{\Her_{n}(\F)} f(z) K_{\varepsilon}^{\alpha,\beta}(z,a^{-1}y) d\omega(z)   
	= \int_{\Her_{n}(\F)} f(z)|\det a|^{\alpha} K_{\varepsilon}^{\alpha,\beta}(a \cdot z ,y) d\omega(z)
\end{equation*}
by Lemma \ref{Lem:covarianceKernelSign}. Then, substituting $ z \mapsto a^{-1}\cdot z =  a^{*} z a$, we have 
\begin{equation}\label{eq:covarianceTH}
\begin{split}
	(T_{\varepsilon}^{\alpha,\beta}f)(a^{-1}y) 
	& = \int_{\Her_{n}(\F)} f(a^{*} z a)|\det a|^{\alpha} K_{\varepsilon}^{\alpha,\beta}(z,y) d\omega(a^{*} z a) \\
	& = \int_{\Her_{n}(\F)} (af)(z) K_{\varepsilon}^{\alpha,\beta}(z,y) d\omega(z)
	= T_{\varepsilon}^{\alpha,\beta}(af) (y)
\end{split}
\end{equation}
by \eqref{eq:noncompact-action} and the $H$-invariance of the measure $d \omega(z)$.
Thus, for any $a,y \in K_{H}$, the estimate \eqref{eq:NormTSign} implies
\begin{equation}\label{eq:estimateCont}
\begin{split}
	|T_{\varepsilon}^{\alpha,\beta}(f)(a^{-1}y)  - T_{\varepsilon}^{\alpha,\beta}(f)(y)|
	= &
	|T_{\varepsilon}^{\alpha,\beta}(af)(y) - T_{\varepsilon}^{\alpha,\beta}(f)(y)| \\
	\leq & 
    % \|\ell_{y}\|_{\mathrm{op}} 
    \|T_{\varepsilon}^{\alpha,\beta}(af-f)\|_{K_{H},\infty} 
	\leq  A_{K_{H}} % \|\ell_{y}\|_{\mathrm{op}} 
    \|af - f\|_{K,\infty}.
\end{split}
\end{equation}
This shows that $T_{\varepsilon}^{\alpha,\beta}(f) \in C(K_{H})$ because $\|af - f\|_{K,\infty} \to 0$ when $a \in K_{H}$ tends to the identity of $K_{H}$.
Moreover, if $ b \in B_{n}(\F)$, Lemma \ref{Lem:covarianceKernelSign} implies
\begin{equation}\label{eq:covarianceTB}
\begin{split}
	 (T_{\varepsilon}^{\alpha,\beta}f)(yb) 
	&= \int_{\Her_{n}(\F)} f(z) K_{\varepsilon}^{\alpha,\beta}(z,yb) d\omega(z)    \\
	&=  |\Delta (b)|^{\beta} \int_{\Her_{n}(\F)} f(z) K_{\varepsilon}^{\alpha,\beta}(z,y) d\omega(z) 
	= |\Delta (b)|^{\beta} (T_{\varepsilon}^{\alpha,\beta}f)(y),
\end{split}
\end{equation}
which shows that $T_{\varepsilon}^{\alpha,\beta}(f) \in \IContH(\eta_{-\beta})$ by the definition \eqref{eq:defIndContG} of $\IContH(\eta_{-\beta})$ and $K_{H}B=H$.
Thus, we prove $ T_{\varepsilon}^{\alpha,\beta} $ is a well-defined map from $ \IContG(\chi_{\alpha}) $ to $\IContH(\eta_{-\beta}) $.
However, the estimate \eqref{eq:NormTSign} and \eqref{eq:covarianceTH} implies that $ T_{\varepsilon}^{\alpha,\beta} $ is continuous and $H$-equivariant.
\end{proof}

Next, let us consider the $L^{2}$-induction.

\begin{theorem}\label{thm:continuity.of.intertwiner}
Assume $\alpha \in \C$ and $\beta \in \C^{n}$ are in the region of convergence \eqref{eq:revised-convergence-region}.   
Then, for any $\varepsilon \in \{-1,1\}^{n}$, 
the $H$-intertwining operator $T_{\varepsilon}^{\alpha,\beta}$ given in \eqref{eq:def-TSign-Cont} extends to a continuous $H$-intertwining operator
\begin{equation*}
	T_{\varepsilon}^{\alpha,\beta} \colon \IHilbert^{G}_{P}(\chi_{\alpha}) \to \IHilbert^{H}_{B_{H}}(\eta_{-\beta}),
\end{equation*}
where $\IHilbert^{G}_{P}(\chi_{\alpha})$ and $\IHilbert^{H}_{B_{H}}(\eta_{-\beta})$ are the  completion of $\IContG(\chi_{\alpha})$ and $\IContH(\eta_{-\beta})$ with respect to the $L^{2}$ norms given in \eqref{eq:DefL2Norm}, respectively.
\end{theorem}

\begin{proof}
Theorem \ref{theorem-condition-convergence-of-Tf} implies that there exists $A_{K_{H}} > 0$ such that we have
\begin{equation*}
 \sup_{y\in K_{H}}|T_{\varepsilon}^{\alpha,\beta}f(y)| \leq A_{K_{H}}\|f\|_{G,\alpha} < \infty.
\end{equation*}
Therefore, we have
\begin{equation*}
	\|T_{\varepsilon}^{\alpha,\beta} f\|_{H,\beta}^{2} = 
	\int_{K_{H}/K_{H} \cap B_{H}}|T_{\varepsilon}^{\alpha,\beta}f(k)|^{2}\,d\bar k
	\leq A_{K_{H}}^{2} \int_{K_{H}/K_{H}\cap B_{H}}\|f\|_{G,\alpha}^{2} \,d\bar k
	= A_{K_{H}}^{2} \|f\|_{G,\alpha}^{2}
\end{equation*}
by \eqref{eq:DefL2Norm},
which completes the proof.
\end{proof}

Finally, we consider the smooth induction.

\begin{theorem}\label{thm:continuity.of.intertwinerSmooth}
Let $\alpha \in \C$ and $\beta \in \C^{n}$ be in the region of convergence \eqref{eq:revised-convergence-region}.  
Then the $H$-intertwining operator $T_{\varepsilon}^{\alpha,\beta} \; (\ee \in \{-1,1\}^{n}) $ given in \eqref{eq:def-TSign-Cont} restricts to a continuous $H$-intertwining operator
\begin{equation}\label{eq:TSmooth}
	T_{\varepsilon}^{\alpha,\beta} \colon \Iinfty^{G}_{P}(\chi_{\alpha}) \to \Iinfty^{H}_{B_{H}}(\eta_{-\beta}),
\end{equation}
where $\Iinfty^{G}_{P}(\chi_{\alpha})$ and $\Iinfty^{H}_{B_{H}}(\eta_{-\beta})$ are given in \eqref{eq:IntroInduction}.
\end{theorem}

\begin{proof}
Let $X \in \fk_{H}$ and $y \in K_{H}$. Then, in the same way as \eqref{eq:estimateCont}, we have
\begin{equation*}
\begin{split}
	\Bigg|\frac{T_{\varepsilon}^{\alpha,\beta}(f)(e^{-tX}y) - T_{\varepsilon}^{\alpha,\beta}(f)(y)}{t} -T_{\varepsilon}^{\alpha,\beta}(Xf)(y) \Bigg|  
	\leq & %\|\ell_{y}\|_{\mathrm{op}} 
    \Bigg\|T_{\varepsilon}^{\alpha,\beta}\Bigg(\frac{e^{tX}f-f}{t} - Xf\Bigg)\Bigg\|_{K_{H},\infty} \\
	\leq &  A_{K_{H}} % \|\ell_{y}\|_{\mathrm{op}} 
    \Bigg\|\frac{e^{tX}f - f}{t} - Xf\Bigg\|_{K,\infty}.
\end{split}
\end{equation*}
This estimate shows that 
if $f \in \Iinfty^{G}_{P}(\chi_{\alpha})$, then we have $T_{\varepsilon}^{\alpha,\beta}(Xf) = X(T_{\varepsilon}^{\alpha,\beta}f)$.
The other statement easily follows from this and the estimate \eqref{eq:NormTSign}, thus, we have the theorem.
\end{proof}

\section{Finite-dimensional image}\label{sec:finite-images}
In this section, we prove Theorem \ref{Thm:IntroFinImage}.  
Throughout in this section, 
we consider $ \alpha \in \C $ and $ \beta = 2 m \; (m \in \Z_{\geq 0}^n) $ in the region of the convergence.  
We also fix $ p, q \in \Z_{\geq 0} $ with $ p + q = n $.  
Let us recall the definition of $T_{p,q}^{\alpha,\beta}$.

\begin{definition}\label{Def:Tpq}
For $\alpha \in \C, $ and $\beta = 2 \betam  \; (m \in \Z^{n}) $ in the region of convergence \eqref{eq:revised-convergence-region}, and $p,q \in \Z_{\geq 0}$ with $p+q = n$,   
we define
\begin{equation}\label{eq:defTpq}
	T_{p,q}^{\alpha, \beta}
	\colon \Iinfty^{G}_{P}(\chi_{\alpha}) \to \Iinfty^{H}_{B_{H}}(\eta_{- \beta}),
	\qquad T_{p,q}^{\alpha,\beta} \coloneqq \sum_{\varepsilon \in \calE_{p,q}} \prod_{k=1}^{n} (\varepsilon_{1} \varepsilon_{2} \cdots \varepsilon_{k})^{\betam_{k} } T_{\varepsilon}^{\alpha,\beta},
\end{equation}
where 
$T_{\varepsilon}^{\alpha,\beta}$ is given in \eqref{eq:TSmooth}, and
\begin{equation}\label{eq:defcalE}
	\calE_{p,q} \coloneqq \{ \varepsilon \in \{-1,1\}^{n}\mid \#\{k \mid \varepsilon_{k} = 1\} = p, \:  \#\{ k \mid \varepsilon_{k} = -1\} = q \}.
\end{equation}	
\end{definition}

In order to determine the kernel of the integral operator $T_{p,q}^{\alpha,\beta}$, we define
\begin{equation}
	\mathbb{O}_{p,q} \coloneqq \bigcup_{ \varepsilon \in \calE_{p,q}} \calorbit_{\varepsilon} \quad \subset  \quad \Her_{n}(\F) \times \Mat_{n}(\F), 
\end{equation}
%
%for $p,q \in \Z_{\geq 0}$ with $p+q=n$,
where  $\calorbit_{\varepsilon}$ is an open orbit given in Lemma \ref{Lem:open-orbits-signature-fiber}.  
It is easy to see that 
\begin{equation}\label{eq:Opq}
	\mathbb{O}_{p,q} = \{(z,y) \in \Her_{n}(\F) \times \Mat_{n}(\F) \mid \sign(y^{*}zy) =(p,q) \},
\end{equation}
where $\sign(y^{*}zy)$ is the signature of the Hermitian matrix $y^{*}zy \in \Her_{n}(\F)$, i.e., the number of positive and negative eigenvalues.
In other words, if we define a projection $\pi \colon \Her_{n}(\F) \times \Mat_{n}(\F) \to \Her_{n}(\F)$ by $\pi(z,y) = y^{*}zy$, then 
$ \bborbit_{p,q} $ can be described as the fiber 
\begin{equation}\label{eq:def:Omega.p.q}
	\mathbb{O}_{p,q} = \pi^{-1}(\Omega_{p,q}), \quad \textrm{ where }\Omega_{p,q} \coloneqq \{z \in \Her_{n}(\F) \mid \sgn(z) = (p,q) \} .
\end{equation}

\begin{lemma}\label{Lem:Tpq-formula}
Suppose $\alpha \in \C$ and $\beta = 2 \betam (\betam \in \Z^{n}) $ are in the region of convergence \eqref{eq:revised-convergence-region}.  
Then, the operator $T_{p,q}^{\alpha,\beta}$ in \eqref{eq:defTpq} is given by
\begin{equation*}
	T_{p,q}^{\alpha,\beta}f(y) = 
	 \int_{\Her_{n}(\F)}
 f(z) |\det z|^\alpha 
	\prod_{k=1}^{n} \Delta_k(y^{*}zy)^{\betam_k}\mathbf{1}_{\mathbb{O}_{p,q}}(z,y)
 d\omega(z),
\end{equation*}
where $\mathbb{O}_{p,q}$ is given in \eqref{eq:Opq}
and we follow Convention \ref{Conv:H.det}.
\end{lemma} 

\begin{proof}
By \eqref{eq:def-Tsignature-Cor} and the definition of $T_{p,q}^{\alpha,\beta}$ in \eqref{eq:defTpq}, we have
\begin{equation*}
	T_{p,q}^{\alpha,\beta}f(y) =\int_{\Her_{n}(\F)}
 f(z) \sum_{\varepsilon \in \calE_{p,q}} \prod_{k=1}^{n} (\varepsilon_{1} \varepsilon_{2} \cdots \varepsilon_{k})^{\betam_{k} } K_{\varepsilon}^{\alpha,\beta}(z,y)
 d\omega(z) .
\end{equation*}
Note that $\sign(P_{k}(z,y)) =\varepsilon_{1} \cdots\varepsilon_{k} \eqqcolon \nu_{k}$ on $(y,z) \in \calorbit_{\varepsilon}$ by the definition \eqref{eq:real-open-orbit-epsilon} of $\calorbit_{\varepsilon}$. Thus,
\begin{align*}
	\prod_{k=1}^{n} 
	\nu_{k}^{\betam_{k} }  K_{\varepsilon}^{\alpha,\beta}(z,y)
	&=
	|D(z,y)|^\alpha
	\prod_{k=1}^n 
	\nu_{k}^{\betam_{k} } |P_k(z,y)|^{\betam_k}
	\charfun_{\calorbit_{\varepsilon}}(z,y) 
\\
	&=	|D(z,y)|^\alpha
	\prod_{k=1}^{n} 
	P_k(z,y)^{\betam_k}
	\charfun_{\calorbit_{\varepsilon}}(z,y)
\end{align*}
by the definition \eqref{eq:def-kernel-signature} of $K_{\varepsilon}^{\alpha,\beta}$ and $\beta = 2m $. 
Therefore, we have
\begin{equation*}
	\sum_{\varepsilon \in \calE_{p,q}} \prod_{k=1}^{n} \nu_{k}^{\betam_{k} }  K_{\varepsilon}^{\alpha,\beta}(z,y)
	=	|D(z,y)|^\alpha 
	\prod_{k=1}^{n} P_k(z,y)^{\betam_k} 
	\sum_{\varepsilon \in \calE_{p,q}}
	\charfun_{\calorbit_{\varepsilon}}(z,y) .
\end{equation*}
By the definitions \eqref{eq:Opq} and \eqref{table:RealRelInv} of $\mathbb{O}_{p,q}$ and $D, P_{k}$, respectively, 
this proves the lemma.
\end{proof}

In order to describe the finite-dimensional image of $T_{p,q}^{\alpha,\beta}$, we need a lemma.

\begin{lemma}\label{Lem:Am}
Let $\beta = 2\betam \; (\betam \in \Z_{\geq 0}^{n}) $, and define a $H$-subrepresentation of $\Iinfty^{H}_{B_{H}}(\eta_{-\beta})$ by
\begin{equation}\label{def:calAm}
	\calA_{m} \coloneqq \{ p \in \Iinfty^{H}_{B_{H}}(\eta_{-\beta}) \mid p \textrm{ is the restriction of } p_{\C} \in \C[H_{\C}]\} .
\end{equation}
Then, $\calA_{m}$ can be extend to a representation of a complexification $H_{\C}$ of $H$, which is given in the table below:
\begin{equation}\label{eq:HC}
\begin{array}{c|ccc}
%\hline 
\F & \R & \C & \bbH \\ \hline
H_{\C} \smallvstrut & \GL_{n}(\C) & \GL_{n}(\C)^{2}  & \GL_{2n}(\C) ,
%\\ \hline
\end{array}
\end{equation} 
and $\calA_{m}$ is isomorphic to an irreducible finite-dimensional $H_{\C}$-representation given in the following table:
\begin{equation}\label{eq:Am.finite-module-identification}
\begin{array}{c|ccc}
\F& \R & \C & \bbH 
\\ \hline
\calA_m \smallvstrut & V_{2 \widetilde m}^* & V_{\widetilde m}^*\boxtimes V_{\widetilde m} & V_{(\widetilde m,\widetilde m)}^* ,
\end{array}
\end{equation}
where we follow the notation in \eqref{eq:def.tildebeta.betabeta}.
\end{lemma}

\begin{proof}
By definition, the extension property of $\calA_{m}$ is immediate.
Moreover, the assumption $\beta = 2 \betam \; (\betam \in \Z_{\geq 0}^{n}) $ guarantees that 
the character $\eta_{-2 \betam}(b)=|\Delta(b)|^{2\betam}$ is 
the restriction of the character $\nu_{m}$ of the complexification $B_{n}(\F)_{\C}$ of $B_{n}(\F)$, which are given as follows:
\begin{equation*}
\begin{array}{c|ccc}
%\hline 
\F & \R & \C & \bbH \\ \hline
B_{n}(\F)_{\C} \smallvstrut & B_{n}(\C) & B_{n}^{+} \times B_{n}^{-} & P_{(2^{n})} \\ 
\hline
\nu_{m} \smallvstrut &\Delta^{2m} &  \Delta^{m} \boxtimes \Delta^{-m} & \Delta^{m},
%\\ \hline
\end{array}
\end{equation*}
%
%where we follow the notation in \S~\ref{subSect:CharHB}.
where we use the notation \eqref{eq:char.HB.R}, \eqref{eq:char.HB.C}, and \eqref{eq:char.HB.H}. 
This means that we have
\begin{equation*}
\calA_{m} \subset \C[H_{\C}]_{B_{n}(\F)_{\C},\nu_{m}} 
\coloneqq \{ p \in \C[H_{\C}] \mid p(hb) = \eta_{-2 m}(b)^{-1} p(h) \:\:\textrm{ for }h\in H_{\C},\: b \in B_{n}(\F)_{\C} \}.
\end{equation*}
Therefore, the lemma follows from the Peter--Weyl theorem applied to the coordinate ring  $ \C[H_\C] \simeq  \bigoplus V_\lambda^* \tensor V_\lambda $.
\end{proof}

Then, we determine the image of 
$T_{p,q}^{\alpha,\beta} \colon \Iinfty^{G}_{P}(\chi_{\alpha}) \to \Iinfty^{H}_{B_{H}}(\eta_{-\beta})$ in \eqref{eq:defTpq}.

\begin{theorem}\label{Thm:FinImage}
Suppose $\alpha \in \C$ and $\beta = 2 \betam \; (\betam \in \Z^{n}) $ are in the region of convergence \eqref{eq:revised-convergence-region}.  
Then, for $p,q \in \Z_{\geq 0}$ with $p+q = n$, the image of $T_{p,q}^{\alpha,\beta} \colon \Iinfty^{G}_{P}(\chi_{\alpha}) \to \Iinfty^{H}_{B_{H}}(\eta_{-\beta})$ of \eqref{eq:defTpq} is given by the following table:
\begin{equation}\label{eq:finite-module-identification}
\begin{array}{c|ccc}
\F& \R & \C & \bbH 
\\ \hline
\Im(T_{p,q}^{\alpha,\beta}) \smallvstrut 
& V_{2 \widetilde m}^* & V_{\widetilde m}^*\boxtimes V_{\widetilde m} & V_{(\widetilde m,\widetilde m)}^* 
\end{array}
\end{equation}
(as a representation of $H_{\C}$ in \eqref{eq:HC}),
where we follow the notation in \eqref{eq:def.tildebeta.betabeta}.
\end{theorem}

\begin{proof}
By Lemma \ref{Lem:Tpq-formula}, the image of $T_{p,q}^{\alpha,\beta} \colon \Iinfty^{G}_{P}(\chi_{\alpha}) \to \Iinfty^{H}_{B_{H}}(\eta_{- \beta})$ of \eqref{eq:defTpq} is contained in (under Convention \ref{Conv:H.det})
\begin{align*}
\calW_m &\coloneqq \cspan{ p_{z}(y) \mid z \in \Her_{n}(\F) } \subset  \Iinfty^{H}_{B_{H}}(\eta_{-\beta}) , 
\\ & \;\; \text{ where } \quad 
p_{z}(y) \coloneqq |\det z|^{\alpha} \prod_{k=1}^{n} \Delta_{k}(y^{*}zy)^{\betam_k} \mathbf{1}_{\mathbb{O}_{p,q}}(z,y) 
\quad ((y, z) \in \GL_n(\F) \times \Her_{n}(\F)) .
\end{align*}
If $z\in \Her_{n}(\F)$ satisfies $\sgn(z) \neq (p,q)$, then we have $p_{z}(y) \equiv 0$ because 
$\sgn(y^{*}zy) = \sgn(z) \neq (p,q)$ and therefore $\mathbf{1}_{\mathbb{O}_{p,q}} (z,y) \equiv 0$ by \eqref{eq:Opq}.
In the same way, if $z\in \Her_{n}(\F)$ satisfies $\sgn(z) = (p,q)$, then we have 
$p_{z}(y) = |\det z|^{\alpha}
	\prod_{k=1}^{n} \Delta_{k}(y^{*}zy)^{\betam_k}$.
Thus, we have
\begin{equation*}
	\calW_m = \cspan{ y \mapsto  |\det z|^{\alpha}
	\prod_{k=1}^{n} \Delta_{k}(y^{*}zy)^{\betam_k} \mid z \in \Her_{n}(\F) }.
\end{equation*}
Note that the assumption \eqref{eq:revised-convergence-region} guarantees that $\beta = 2m \; (\betam \in \Z_{\geq 0}^{n}) $, 
and therefore the functions $y \mapsto |\det z|^{\alpha} \prod_{k=1}^{n} \Delta_{k}(y^{*}zy)^{\betam_k}$ are contained in $\calA_{m}$ given in \eqref{def:calAm} because $m_{k} \geq 0$.
Thus, it is sufficient to prove that $ T_{p,q}^{\alpha,\beta} \neq 0 $ by Lemma \ref{Lem:Am}.
	
Lemma \ref{Lem:Tpq-formula} implies that the operator $ T_{p,q}^{\alpha,\beta}$ is given by the integral on some open subset with the continuous kernel.
Therefore, we can take a nonnegative function whose support is contained in an open subset on which the sign of the kernel is constant.
Then, the value of $ T_{p,q}^{\alpha,\beta}$ at such function must be nonzero (if the function is nonzero) as desired.
Thus, we have the theorem.
\end{proof}

\begin{corollary}
Let $\alpha \in \C$ and $\beta = 2\betam \; (\betam \in \Z^{n}) $ be in the region of convergence \eqref{eq:revised-convergence-region}.  
Then, the restriction of the degenerate principal series $ \Iinfty^{G}_{P}(\chi_{\alpha}) $ of \eqref{eq:IntroInduction} to $H$
has (at least) $ (n + 1) $ finite-dimensional quotients, which are isomorphic to the representation indicated in \eqref{eq:finite-module-identification}.
\end{corollary}

\begin{proof}
For any $ (p, q) $ with $ p + q = n $, the image $ \Im(T_{p,q}^{\alpha,\beta}) $ of $T_{p,q}^{\alpha,\beta}$ does not depend on $ (p, q) $ and coincides with the same space indicated in \eqref{eq:finite-module-identification} by Theorem \ref{Thm:FinImage}. 
Thus, it is sufficient to prove that these $(n+1)$-intertwiners $T_{p,q}^{\alpha,\beta}$ are linearly independent.
Testing on smooth functions on $\Her_{n}(\F)$ with compact support in $\Omega_{p,q}$ shows that these $(n+1)$-intertwiners are in fact linearly independent by Lemma \ref{Lem:Tpq-formula}, where $\Omega_{p,q}$ is given in \eqref{eq:def:Omega.p.q}.
This shows the corollary.
\end{proof}

\section*{Acknowledgments}
The first author was partially supported by Grant-in-Aid for Scientific Research C (21K03184 and 25K06938), Japan Society for the Promotion of Science (JSPS). 
The second author was partially supported by Grant-in-Aid for Early-Career Scientists (25K17259), Japan Society for the Promotion of Science (JSPS). 

% This is for bibtex
%\bibliographystyle{alpha}
%\bibliography{bib_RDFV.bib}

% This is for biber
\printbibliography

\end{document}